\documentclass[11pt,a4paper]{amsart}
\usepackage[utf8]{inputenc}
\usepackage{amssymb,mathtools}
\usepackage[margin=2.7cm]{geometry}
\usepackage{tikz}
\usetikzlibrary{patterns}
\usepackage[hidelinks]{hyperref}

\newtheorem{thm}{Theorem}[section]
\newtheorem{prop}[thm]{Proposition}
\newtheorem{lem}[thm]{Lemma}

\theoremstyle{remark}
\newtheorem{rem}[thm]{Remark}
\numberwithin{equation}{section}

\newcommand{\R}{\mathbb{R}}
\newcommand{\N}{\mathbb{N}}
\newcommand{\Om}{\Omega}
\newcommand{\eps}{\varepsilon}
\newcommand{\abs}[1]{\lvert #1\rvert}
\newcommand{\n}[1]{\lVert #1\rVert}
\newcommand{\J}{\mathbf{j}}
\newcommand{\lam}{\lambda^*}
\newcommand{\W}{\mathcal{W}}
\newcommand{\Cc}{\mathcal{C}}
\newcommand{\e}{\mathsf{e}}
\DeclareMathOperator{\spn}{span}

\DeclareMathOperator{\dv}{div}

\title[Non-LS eigenvalues of the $p$-Laplacian for every $p\neq2$]{Non-Ljusternik--Schnirelmann eigenvalues of the Dirichlet $p$-Laplacian for every $p\neq2$}

\author[J. Fern\'andez Bonder]{Juli\'an Fern\'andez Bonder}
\address{Departamento de Matem\'atica, Facultad de Ciencias Exactas y Naturales, Universidad de Buenos Aires, Buenos Aires, Argentina, and Instituto de C\'alculo UBA-CONICET, Buenos Aires, Argentina}
\email{jfbonder@dm.uba.ar}

\author[J. P. Pinasco]{Juan Pablo Pinasco}
\address{Departamento de Matem\'atica, Facultad de Ciencias Exactas y Naturales, Universidad de Buenos Aires, Buenos Aires, Argentina, and IMAS, UBA-CONICET, Buenos Aires, Argentina}
\email{jpinasco@dm.uba.ar}

\date{December 2026}

\begin{document}

\begin{abstract}
In this work we study the question of whether the Ljusternik--Schnirelmann (LS) procedure gives all
the eigenvalues of the Dirichlet $p$-Laplacian. We show that the answer is negative for every
$p\ne2$ and in every dimension $n\ge2$: there is a smooth bounded domain with an eigenvalue strictly
between the second and the third LS eigenvalues. The same domain can be used for all the exponents
in a given compact subset of $(1,2)$ or of $(2,\infty)$. The existence of non-LS eigenvalues was known
only for $p$ close to $2$. The domain is obtained from three equal cubes and two small auxiliary cells, which are connected
through small holes in their common walls. The proof relies on a version of Clarkson's inequality for the energy
released by a hole, which is strict exactly when $p\ne2$.
\end{abstract}

\maketitle

\section{Introduction}

In this work we study the eigenvalue problem for the $p$-Laplace operator with Dirichlet
boundary conditions,
\begin{equation}\label{e:eig}
-\Delta_pu:=-\dv\big(\abs{\nabla u}^{p-2}\nabla u\big)=\lambda\abs u^{p-2}u\quad\text{in }\Om,\qquad u=0\quad\text{on }\partial\Om,
\end{equation}
where $\Om\subset\R^n$ is a bounded domain and $1<p<\infty$. We say that $\lambda\in\R$ is
an \emph{eigenvalue} if \eqref{e:eig} has a nontrivial weak solution
$u\in W^{1,p}_0(\Om)$, and we denote by $\sigma_p(\Om)$ the set of eigenvalues. They are
the critical values of the Rayleigh quotient
\[
R(u)=R(u;\Om)=\frac{\int_\Om\abs{\nabla u}^p}{\int_\Om\abs u^p},\qquad u\in W^{1,p}_0(\Om)\setminus\{0\}.
\]

When $p=2$ the spectral theorem gives a complete description of $\sigma_2(\Om)$. When
$p\ne2$ there is no such theorem. However, the quotient is even, and this is enough to
apply the theory of Ljusternik and Schnirelmann \cite{LS}. Let $\gamma(A)$ be the
Krasnosel'ski\u{\i} genus \cite{Kra} of a compact symmetric set
$A\subset W^{1,p}_0(\Om)\setminus\{0\}$, and let $\Sigma_k$ be the family of such sets with
$\gamma(A)\ge k$. Then the numbers
\begin{equation}\label{e:LS}
\lambda_k(p;\Om)=\inf_{A\in\Sigma_k}\ \max_{u\in A}R(u),\qquad k\in\N,
\end{equation}
are eigenvalues of \eqref{e:eig} and they tend to infinity. See \cite{GAP}, and
\cite{Ama,FNSS,Szu} for the abstract theory. We call them the \emph{LS eigenvalues}, and we
write $\lambda_k(\Om)$ when $p$ is clear. It is a natural question whether this procedure
gives all the eigenvalues, namely
\begin{equation}\label{e:question}
\text{is it true that}\quad\sigma_p(\Om)=\{\lambda_k(p;\Om)\}_{k\in\N}\,?
\end{equation}
Almost everything that is known about the higher part of the spectrum is known through
\eqref{e:LS}, so the question is whether we are looking at the whole spectrum or only at a
part of it. It appears in the work of Friedlander \cite{Fri}, and since then in most works
on higher eigenvalues. See for instance \cite{Lin08,PAO,Dra}.

Let us recall what is known. The first eigenvalue $\lambda_1(p;\Om)$ is simple and
isolated. See \cite{Ana,Lin90,Lin92}. The set $\sigma_p(\Om)$ is closed \cite{Lin08}, hence
there is a second eigenvalue, and it is $\lambda_2(p;\Om)$. See \cite{AT,CFG,DR}. So there
are no eigenvalues between $\lambda_1$ and $\lambda_2$, and the first gap where something
can happen is the one between $\lambda_2$ and $\lambda_3$. In dimension $n=1$ the answer to
\eqref{e:question} is positive. See \cite{FNSS,FBP}.

That the minimax method does not give, in general, all the critical levels of a nonlinear
problem was already observed by Fu\v{c}\'ik, Ne\v{c}as, J. Sou\v{c}ek and V. Sou\v{c}ek
\cite[p.~315]{FNSS2}. For the $p$-Laplacian, eigenvalues which are not LS were first found by Binding and Rynne \cite{BR},
for every $p\ne2$, in a one-dimensional periodic problem with a potential or a weight and, as a consequence, in a
weighted Neumann problem in a solid torus. See also \cite{DT,Dra}, and
\cite{BF} for a subhomogeneous problem in the union of two disjoint balls. For the problem \eqref{e:eig} itself, the first
negative answer is very recent and it is due to Bobkov \cite{Bob}, for $p>2$ close to $2$
in planar rectangles close to the square. In \cite{FBS}, together with A. Salort, we
showed that, for $p$ close to $2$, the answer depends on the multiplicity of the eigenvalues of
the Laplacian. If $\Om$ is convex or of class $C^{1,\alpha}$ and these eigenvalues are simple
below some level, then below that level the spectrum of the $p$-Laplacian is finite and it only
has LS eigenvalues. On the other hand, non-LS eigenvalues exist for every $p\ne2$ close to $2$
in some fixed boxes of every dimension $n\ge2$. These results are perturbative in $p$: the
non-LS eigenvalues of \cite{Bob,FBS} come from a multiple eigenvalue of the Laplacian, which splits when $p$ moves away
from $2$. To our knowledge, nothing was known for \eqref{e:eig} when $p$ is far from $2$.

In this paper we remove this restriction, and the main result is the following theorem:

\begin{thm}\label{t:main}
Let $n\ge2$ and $1<p<\infty$, $p\neq2$. Then, there exist a bounded domain $\Om\subset\R^n$
of class $C^\infty$ and an eigenvalue $\mu$ of the Dirichlet $p$-Laplacian in $\Om$ such that
\[
\lambda_2(p;\Om)<\mu<\lambda_3(p;\Om).
\]
In particular, $\mu$ is not an LS eigenvalue.
\end{thm}

The same holds if the genus is replaced by the other indices which are used in the
literature, see Remark~\ref{r:other}. Moreover, the same domain can be used for all the exponents in a compact set, on each side of $2$:

\begin{thm}\label{t:interval}
Let $n\ge2$ and let $J$ be a compact subset of $(1,2)$ or of $(2,\infty)$. Then, there is a bounded
domain $\Om\subset\R^n$ of class $C^\infty$ such that, for every $p\in J$, the Dirichlet
$p$-Laplacian in $\Om$ has an eigenvalue strictly between $\lambda_2(p;\Om)$ and
$\lambda_3(p;\Om)$.
\end{thm}

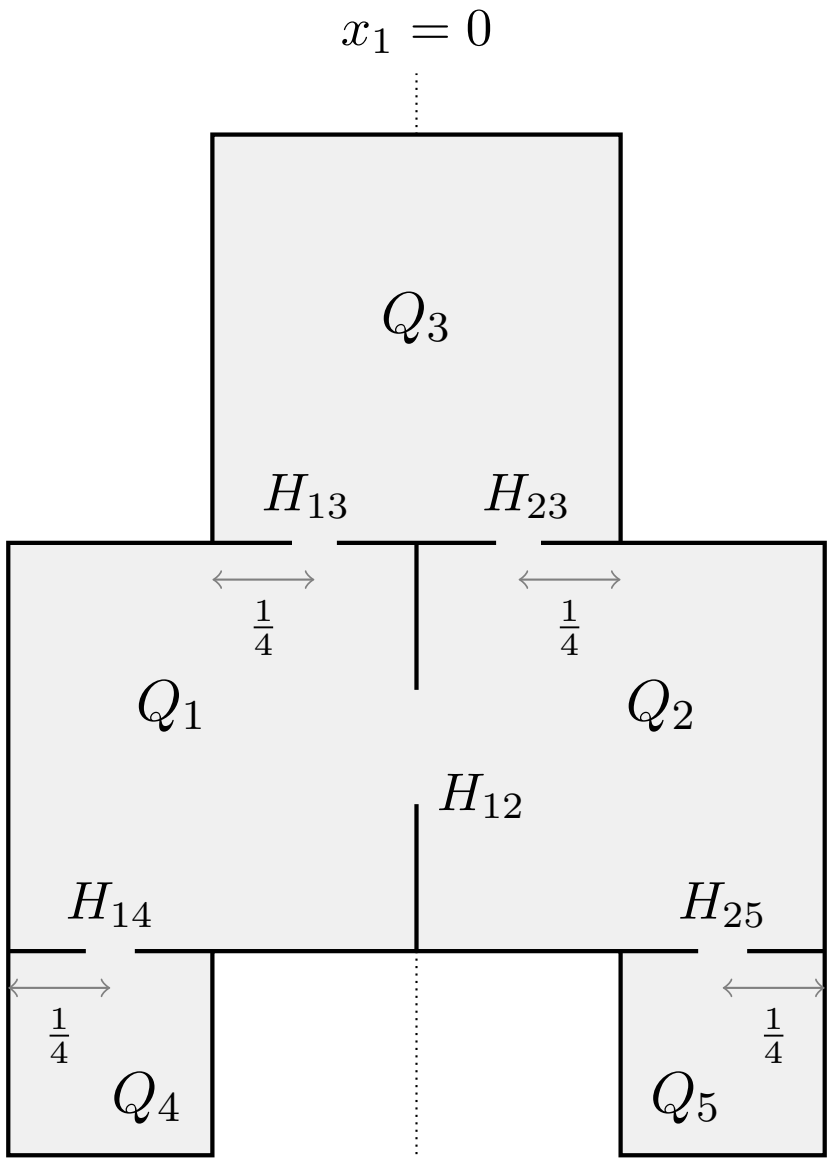
\begin{figure}[ht]
\centering
\begin{tikzpicture}[scale=2.7]
\fill[gray!12] (-1,-1) rectangle (1,0);
\fill[gray!12] (-0.5,0) rectangle (0.5,1);
\fill[gray!12] (-1,-1.5) rectangle (-0.5,-1);
\fill[gray!12] (0.5,-1.5) rectangle (1,-1);
\draw[thick] (-0.305,0)--(-1,0)--(-1,-1.5)--(-0.5,-1.5)--(-0.5,-1)--(0.5,-1)--(0.5,-1.5)--(1,-1.5)--(1,0)--(0.305,0);
\draw[thick] (-0.195,0)--(0.195,0);
\draw[thick] (-0.5,0)--(-0.5,1)--(0.5,1)--(0.5,0);
\draw[thick] (-1,-1)--(-0.81,-1) (-0.69,-1)--(-0.5,-1);
\draw[thick] (1,-1)--(0.81,-1) (0.69,-1)--(0.5,-1);
\draw[thick] (0,0)--(0,-0.36) (0,-0.64)--(0,-1);
\node at (-0.6,-0.4) {$Q_1$};
\node at (0.6,-0.4) {$Q_2$};
\node at (0,0.55) {$Q_3$};
\node at (-0.66,-1.36) {$Q_4$};
\node at (0.66,-1.36) {$Q_5$};
\node[above] at (-0.27,0.01) {\small$H_{13}$};
\node[above] at (0.27,0.01) {\small$H_{23}$};
\node[right] at (0.0,-0.62) {\small$H_{12}$};
\node[above] at (-0.75,-0.99) {\small$H_{14}$};
\node[above] at (0.75,-0.99) {\small$H_{25}$};
\draw[densely dotted] (0,1)--(0,1.15) node[above] {\small$x_1=0$};
\draw[densely dotted] (0,-1)--(0,-1.5);
\draw[<->,gray] (-0.5,-0.09)--(-0.25,-0.09) node[midway,below,black] {\scriptsize$\frac14$};
\draw[<->,gray] (0.25,-0.09)--(0.5,-0.09) node[midway,below,black] {\scriptsize$\frac14$};
\draw[<->,gray] (-1,-1.09)--(-0.75,-1.09) node[midway,below,black] {\scriptsize$\frac14$};
\draw[<->,gray] (0.75,-1.09)--(1,-1.09) node[midway,below,black] {\scriptsize$\frac14$};
\end{tikzpicture}
\caption{The domain $\Om_r$ in the plane. The cells $Q_1,Q_2,Q_3$ are equal squares, and $Q_4,Q_5$ are two small auxiliary cells. The holes $H_{13}$ and $H_{23}$ have radius $r$, the holes $H_{14}$ and $H_{25}$ have radius $\rho r$, and $H_{12}$ has radius $Kr$. The distances which are marked make the normal derivatives of the eigenfunctions equal at the four holes $H_{13},H_{23},H_{14},H_{25}$. The domain is symmetric with respect to $x_1=0$, and the non-LS eigenvalue is the first eigenvalue of its left half.}\label{f:dom}
\end{figure}

Let us explain the idea of the proof. Fix $p$, and let $Q_1,Q_2,Q_3$ be \emph{disjoint} bounded domains
such that the first eigenvalue of the Dirichlet $p$-Laplacian is the same in the three of them, that is,
\[
\lambda_1(p;Q_1)=\lambda_1(p;Q_2)=\lambda_1(p;Q_3)=:\lam .
\]
Let $\varphi_i$ be a first eigenfunction in $Q_i$, extended by zero. Since the supports do not overlap, every function $\sum_ia_i\varphi_i$, with
$a\in\R^3\setminus\{0\}$, is an eigenfunction of \eqref{e:eig} in the union $Q_1\cup Q_2\cup Q_3$, with the same eigenvalue $\lam$. So the
eigenfunctions of the union with eigenvalue $\lam$ form, together with zero, a \emph{linear} space of dimension three. This is what
happens at a multiple eigenvalue of the Laplacian, but here the degeneracy is given by the
geometry. We take three equal cubes, placed as bricks as in Figure~\ref{f:dom}. They have the same first
eigenvalue for all $p$ at the same time. We connect them by opening holes in their common walls, of radius proportional to a small parameter $r$. The holes lower the energy, and
the level $\lam$ splits at order $r^n$. Roughly speaking, the smallest Rayleigh quotient of a function which is close to $\sum_ia_i\varphi_i$, with
$\sum_i\abs{a_i}^p=1$, is
\[
\lam+r^nF(a)+o(r^n),
\]
where $F$ is a function on $\R^3$ which is computed explicitly from what happens at each hole; it is defined in \eqref{e:F}. This function plays the role that the derivative of the Rayleigh quotient
with respect to $p$ plays in \cite{FBS}.

Let us describe what happens at a hole. After a dilation the wall is the hyperplane $\{y_n=0\}$ and, near it, the function $\sum_ia_i\varphi_i$ looks like
\[
\ell_{\alpha,\beta}(y)=\alpha\,y_n^++\beta\,y_n^-,
\]
where $\alpha$ and $\beta$ are its inner normal derivatives on the two sides of the wall. When we open the hole $\{y_n=0,\ \abs{y'}<1\}$, this function can be modified near the hole in order to
decrease its energy. We denote by $T(\alpha,\beta)$ the largest amount of energy that can be released in this way,
\[
T(\alpha,\beta)=\sup_w\int\big(\abs{\nabla\ell_{\alpha,\beta}}^p-\abs{\nabla\ell_{\alpha,\beta}+\nabla w}^p\big)\,dy\ \ge0,
\]
where $w$ runs over the Lipschitz functions with compact support which vanish on the wall outside the hole; see Section~\ref{s:hole}. Then $F(a)$ is minus the sum of the energies released at
the holes, each one multiplied by the $n$-th power of the radius of the hole divided by $r$.

If $p=2$ then $T(\alpha,\beta)=c\,(\alpha+\beta)^2$, and in particular $T(\alpha,\beta)+T(\alpha,-\beta)=2T(\alpha,0)+2T(0,\beta)$. The key point of the paper is that this identity fails for every $p\ne2$, with a definite sign. We show that, if $\alpha\beta\ne0$,
\[
T(\alpha,\beta)+T(\alpha,-\beta)\ \begin{cases}>2T(\alpha,0)+2T(0,\beta)&\text{if }p<2,\\ <2T(\alpha,0)+2T(0,\beta)&\text{if }p>2.\end{cases}
\]
See Proposition~\ref{p:clark}. This is a consequence
of Clarkson's inequalities \cite{Cla} and of the strong maximum principle, and it is the
only place where we use that $p\ne2$. In terms of $F$, it says that $F(1,-1,1)$ is different from $F(1,-1,0)+F(0,0,1)$: it is smaller if $p<2$ and larger if $p>2$. This is what we need to separate the
level of the odd vector $(1,-1,0)$ from the LS levels, as follows. The domain is symmetric, and the eigenfunction which
is odd with respect to the symmetry is close to a multiple of $\varphi_1-\varphi_2$. Its eigenvalue $\mu_r$ is easy to expand. With
the inequality above we can adjust two parameters of the domain so that $\mu_r$ is trapped
between an upper bound for $\lambda_2$ and a lower bound for $\lambda_3$. One of them is the size of the hole
between $Q_1$ and $Q_2$. The other one is the size of a hole which connects each of these two cubes with a
small auxiliary cell, whose only role is to lower a little the levels of $Q_1$ and $Q_2$. Far from $p=2$
the difficulty was the lower bound for $\lambda_3$. We obtain it by minimizing the Rayleigh quotient on a
subspace of codimension two (Lemma~\ref{l:inf}).

Domains made of rooms and passages are classical, see \cite{CH,Maz}, where they are used
for the Neumann problem. For the Dirichlet Laplacian there is a large literature on the behaviour of
the eigenvalues under singular perturbations of the domain. Let us mention the splitting of
multiple eigenvalues when the boundary condition is changed in a small set \cite{Gad} and in domains with small
perforations \cite{ALM}, the effect of a thin tube which connects two domains \cite{AFT}, and
the bounds of Exner and Vugalter \cite{EV} for two parallel strips or layers which are coupled by
small windows in their common boundary. The last situation is the closest to ours. In
these works the problem is linear, and the splitting of a multiple eigenvalue is described by the
eigenvalues of a matrix. When $p\ne2$ the matrix is replaced by the function $F$, and the function $T$ is not a quadratic form.
This is what leaves room for one more critical value.

The paper is organized as follows. In Section~\ref{s:prel} we collect the tools that we
need. In Section~\ref{s:hole} we study the problem at a hole, and in Section~\ref{s:domain}
we construct the domain. Section~\ref{s:asym} is devoted to the asymptotic bounds, and in
Section~\ref{s:proofs} we prove the theorems. In Section~\ref{s:tubes} we show that the holes can be replaced by short tubes, so that the cells do not share their walls. Finally, in Section~\ref{s:concl} we make some remarks and
discuss some open problems.

\section{Preliminaries}\label{s:prel}

\subsection{Notation and elementary inequalities}
Throughout, $n\ge2$ is fixed, $J$ is a compact subset of $(1,\infty)$, and $p\in J$. We assume that $2\notin J$ only where we say it. We denote by $c,C$ positive constants which depend only on $n$ and $J$, unless otherwise stated. In particular, they are uniform for $p\in J$. When $p$ varies we write it as a subscript, as in $R_p$, $I_p$ or $T_p$, and when it is fixed we omit it. We write $\n\cdot_q$ for the norm of $L^q$. For an open set $\Om$, the space $W^{1,p}_0(\Om)$ is the closure of $C^\infty_c(\Om)$
in $W^{1,p}$, and its elements are extended by zero outside $\Om$. A function $u\in W^{1,p}(\Om)$ which is continuous in $\overline\Om$ and vanishes on $\partial\Om$ belongs to $W^{1,p}_0(\Om)$. Weak solutions of $-\Delta_pu=f$ are understood with test functions in
$W^{1,p}_0(\Om)$.

For a vector or a number $\xi$ we write $\J(\xi)=\abs\xi^{p-2}\xi$, with $\J(0)=0$, and
\[
E(\xi,\eta)=\abs{\xi+\eta}^p-\abs\xi^p-p\,\J(\xi)\cdot\eta\ \ge0 .
\]
We use the following well-known inequalities, whose constants can be chosen uniformly for $p\in J$, and where the right-hand sides are understood as $0$ if $p<2$ and the vectors involved vanish:
\begin{align}
&c\,(\abs\xi+\abs\eta)^{p-2}\abs\eta^2\le E(\xi,\eta)\le C(\abs\xi+\abs\eta)^{p-2}\abs\eta^2,\label{e:E}\\
&(\J(\xi+\eta)-\J(\xi))\cdot\eta\ge c\,(\abs\xi+\abs\eta)^{p-2}\abs\eta^2,\label{e:mon}\\
&\abs\xi^p+\abs\zeta^p-2\,\Big|\frac{\xi+\zeta}2\Big|^p\ge c\,(\abs\xi+\abs\zeta)^{p-2}\abs{\xi-\zeta}^2,\label{e:uc}
\end{align}
Inequality \eqref{e:uc} follows from \eqref{e:E}, applied at the midpoint with $\eta=\pm\frac12(\xi-\zeta)$. From \eqref{e:E} we also get, for every $M>0$,
\begin{equation}\label{e:EM}
E(\xi,\eta)\ge c_M\abs\eta^p-C_M\qquad\text{if }\abs\xi\le M .
\end{equation}

\begin{lem}[Clarkson's inequality, pointwise]\label{l:clarkson}
Let $x,y\in\R^n$. If $1<p<2$ then $\abs{x+y}^p+\abs{x-y}^p\le2\abs x^p+2\abs y^p$, and if $p>2$ the opposite inequality holds. In both cases the inequality is strict if $x\neq0\neq y$.
\end{lem}
\begin{proof}
By the parallelogram identity, $\abs{x+y}^2+\abs{x-y}^2=2(\abs x^2+\abs y^2)$. If $p<2$ the function $s\mapsto s^{p/2}$ is concave and subadditive, so
\[
\abs{x+y}^p+\abs{x-y}^p\le2\big(\abs x^2+\abs y^2\big)^{p/2}\le2\abs x^p+2\abs y^p,
\]
and the second inequality is strict if $x\neq0\neq y$. If $p>2$ the function is convex and superadditive, and both inequalities are reversed.
\end{proof}

We denote by
\begin{equation}\label{e:Gamma}
\Gamma(x,y)=\Big|\,2\abs x^p+2\abs y^p-\abs{x+y}^p-\abs{x-y}^p\,\Big|\ \ge0
\end{equation}
the defect in Lemma~\ref{l:clarkson}. It is continuous, and $\Gamma(x,y)>0$ if $x\neq0\neq y$ and $p\neq2$.

\subsection{The genus and the LS eigenvalues}
Let $A\subset W^{1,p}_0(\Om)\setminus\{0\}$ be compact and symmetric. Its genus $\gamma(A)$ is the least $m\in\N$ such that there is a continuous odd map $A\to\R^m\setminus\{0\}$. We use the following properties; see \cite{Rab,Szu}.
\begin{itemize}
\item[(G1)] If $\gamma(A)\ge k$ and $h\colon A\to\R^{k-1}$ is continuous and odd, then $h$ vanishes at some point of $A$.
\item[(G2)] If $g\colon A\to W^{1,p}_0(\Om)\setminus\{0\}$ is continuous and odd, then $\gamma(g(A))\ge\gamma(A)$.
\item[(G3)] If $A$ is homeomorphic, by an odd homeomorphism, to the unit sphere of $\R^k$, then $\gamma(A)=k$.
\end{itemize}
The numbers $\lambda_k(\Om)$ defined in \eqref{e:LS} form a nondecreasing sequence, since $\Sigma_{k+1}\subset\Sigma_k$. By (G1), if $Y\subset W^{1,p}_0(\Om)$ is the set of common zeros of $k-1$ continuous linear functionals, then every $A\in\Sigma_k$ meets $Y$, and therefore
\begin{equation}\label{e:lower}
\lambda_k(\Om)\ge\inf\{R(u):u\in Y\setminus\{0\}\}.
\end{equation}
By (G2), if $\Cc\subset\R^m\setminus\{0\}$ is compact and symmetric with $\gamma(\Cc)\ge k$ and $a\mapsto u_a$ is a continuous odd map from $\Cc$ into $W^{1,p}_0(\Om)\setminus\{0\}$, then
\begin{equation}\label{e:upper}
\lambda_k(\Om)\le\max_{a\in\Cc}R(u_a).
\end{equation}

We also recall the basic facts about the first eigenvalue of a bounded open set $\Om$, not necessarily connected. The number $\lambda_1(\Om)=\min R$ is attained, and its minimizers are the first eigenfunctions. If $\Om$ is connected, $\lambda_1(\Om)$ is simple and its
eigenfunctions do not change sign \cite{Ana,Lin90}; we denote by $\varphi_\Om$ the positive one with $\n{\varphi_\Om}_p=1$. If $\Om'\subset\Om$ then $\lambda_1(\Om)\le\lambda_1(\Om')$. If moreover $\Om$ is connected and $\Om\setminus\Om'$ has positive measure, the inequality is
strict: otherwise a first eigenfunction of $\Om'$, extended by zero, would be a first eigenfunction of $\Om$ which vanishes in a set of positive measure.

\subsection{Boxes and walls}
We use three classical results on the $p$-Laplacian.
\begin{itemize}
\item[(C1)] \emph{$L^\infty$ bound.} Let $\Om$ be a bounded open set and let $u\in W^{1,p}_0(\Om)$ be a weak solution of $-\Delta_pu=f$ in $\Om$ with $\abs f\le a\abs u^{p-1}+b$. Then $\n u_\infty\le C$, with $C$ depending only on $n$, $J$, $\abs\Om$, $a$, $b$ and $\n u_p$. This
follows from Moser's iteration; see \cite{Ser}. The constant is uniform for $p\in J$ if the iteration starts from the Sobolev inequality in $W^{1,s}_0(\Om)$ with $s=\frac{np}{n-1+p}$, because $s\le p$ and $n-s=\frac{n(n-1)}{n-1+p}$ is bounded below.
\item[(C2)] \emph{Interior regularity} \cite{DiB,Tol,Lie91}. There is $\beta\in(0,1)$, depending only on $n$ and $J$, such that if $V$ is a weak solution of $-\Delta_pV=f$ in a ball $B_2$ with $\abs V\le M$ and $\abs f\le M$, then $\n V_{C^{1,\beta}(\overline{B_1})}\le C(n,J,M)$. The fact that $\beta$ and $C$ do not depend on $p\in J$ follows from \cite[Theorem~1.7]{Lie91}.
\item[(C3)] \emph{Strong maximum principle and Hopf's lemma} \cite{Vaz}. Let $D$ be a domain and let $u\in C^1(D)$, $u\ge0$, be a weak solution of $-\Delta_pu=f\ge0$ in $D$. Then either $u\equiv0$ or $u>0$ in $D$. In the second case, if $x_0\in\partial D$ satisfies an
interior ball condition, $u$ is $C^1$ up to the boundary near $x_0$ and $u(x_0)=0$, then $\partial_\nu u(x_0)>0$, where $\nu$ is the inner normal.
\end{itemize}

A \emph{box} is a set $Q=\prod_{i=1}^n(a_i,b_i)$. Boxes are convenient because odd reflections across their faces preserve the equation.

\begin{lem}[Regularity in boxes]\label{l:box}
Let $Q\subset\R^n$ be a box whose sides have lengths between $d$ and $1/d$, and let $v\in W^{1,p}_0(Q)$ be a weak solution of $-\Delta_pv=f$ in $Q$ with $\n f_\infty\le A$. Then $v\in C^{1,\beta}(\overline Q)$ and $\n v_{C^{1,\beta}(\overline Q)}\le C$, with $\beta$ as in
\textup{(C2)} and $C$ depending only on $n$, $J$, $d$ and $A$.
\end{lem}
\begin{proof}
Testing the equation with $v$ we get $\n{\nabla v}_p^{p-1}\le C$, and by (C1) $\n v_\infty\le C$. Let $V$ and $\tilde f$ be the extensions of $v$ and $f$ to $\R^n$ by successive odd reflections across the faces of $Q$ and of its translates. Then $V\in W^{1,p}_{loc}(\R^n)$,
and we claim that $-\Delta_pV=\tilde f$ in $\R^n$. Indeed, let $\psi\in C^\infty_c(\R^n)$. Changing variables in each translate of $Q$ we obtain $\int\J(\nabla V)\cdot\nabla\psi=\int_Q\J(\nabla v)\cdot\nabla\Psi$ and $\int\tilde f\psi=\int_Qf\Psi$, where $\Psi$ is the sum,
with the signs of the reflections, of the reflected copies of $\psi$ on $\overline Q$. The sum is finite, and on each face of $Q$ its terms cancel in pairs. Hence $\Psi$ is Lipschitz and vanishes on $\partial Q$, so it is admissible in the equation of $v$, and the claim
follows. Since $V$ and $\tilde f$ are bounded, (C2) gives the estimate.
\end{proof}

In particular, the first eigenfunction $\varphi_Q$ of a box belongs to $C^{1,\beta}(\overline Q)$, since it is bounded by (C1), and by (C3) its inner normal derivative is positive at every point in the relative interior of a face.

\begin{lem}[Gauss--Green formula in a box]\label{l:GG}
Let $Q$ be a box and let $X\in C(\overline Q;\R^n)$ have distributional divergence $\dv X\in L^\infty(Q)$. Then, for every $w\in W^{1,p}(Q)$,
\[
\int_QX\cdot\nabla w=-\int_Q(\dv X)\,w+\int_{\partial Q}(X\cdot\nu_{\rm out})\,w ,
\]
where $\nu_{\rm out}$ is the outer normal and $w$ is understood on $\partial Q$ in the sense of traces.
\end{lem}
\begin{proof}
For $w$ Lipschitz we apply the divergence theorem in a slightly smaller concentric box to the mollifications of $X$, which converge uniformly there and have bounded divergences which converge in $L^1$. Then we let the smaller box increase to $Q$. The general case follows by
density and by the continuity of the trace.
\end{proof}

\begin{lem}[Odd reflection]\label{l:odd}
Let $\Om\subset\R^n$ be a bounded open set which is invariant under the reflection $\sigma(x_1,x')=(-x_1,x')$, and let $\Om^-=\Om\cap\{x_1<0\}$. Then $\lambda_1(\Om^-)$ is an eigenvalue of \eqref{e:eig} in $\Om$, with an eigenfunction which is odd with respect to $\sigma$. If $\Om$ is connected, then $\Om^-$ is connected and this eigenfunction has exactly two nodal domains.
\end{lem}
\begin{proof}
Let $u$ be a first eigenfunction of $\Om^-$, $\mu=\lambda_1(\Om^-)$, and let $U$ be the extension of $u$ which is odd with respect to $\sigma$. Then $U\in W^{1,p}_0(\Om)$. If $\psi\in C^\infty_c(\Om)$, the function $\psi-\psi\circ\sigma$ is Lipschitz and vanishes on
$\partial\Om^-$, so it is admissible in the equation of $u$. Changing variables in $\{x_1>0\}$,
\[
\int_{\Om}\J(\nabla U)\cdot\nabla\psi=\int_{\Om^-}\J(\nabla u)\cdot\nabla(\psi-\psi\circ\sigma)=\mu\int_{\Om^-}\J(u)(\psi-\psi\circ\sigma)=\mu\int_{\Om}\J(U)\psi .
\]
Let $\Om$ be connected, and suppose that $\Om^-=A_1\cup A_2$ with $A_1,A_2$ open, disjoint and nonempty. Each point of $\Om\cap\{x_1=0\}$ is the centre of a ball contained in $\Om$, whose left half is connected and is contained either in $A_1$ or in $A_2$. Let $\Om_i$ be the union of $A_i$, $\sigma(A_i)$ and the points of the hyperplane which correspond to $A_i$. Then $\Om_1$ and $\Om_2$ are open, disjoint and nonempty, and their union is $\Om$, a contradiction. So $\Om^-$ is connected, $u$ does not vanish in $\Om^-$, and the nodal domains of $U$ are $\Om^-$ and $\sigma(\Om^-)$.
\end{proof}

We also need two inequalities near a flat wall. Let $B_R$ be the ball of $\R^n$ with centre $0$ and radius $R$, $B_R^\pm=B_R\cap\{\pm y_n>0\}$, and $y=(y',y_n)$.

\begin{lem}[Trace]\label{l:trace}
Let $w\in W^{1,1}(B_2^+)$ have zero trace on $\{y_n=0,\ 1<\abs{y'}<2\}$. Then
\[
\int_{\{y_n=0,\,\abs{y'}<1\}}\abs w\,dy'\le C\int_{B_2^+}\abs{\nabla w}\,dy .
\]
\end{lem}
\begin{proof}
This follows from the trace inequality in $W^{1,1}(B_2^+)$ and from the Poincaré inequality for functions whose trace vanishes on a part of the boundary of positive measure.
\end{proof}

\begin{lem}[Modular Poincaré inequality in half annuli]\label{l:poin}
Let $\Phi\colon[0,\infty)\to[0,\infty)$ be convex and increasing, with $\Phi(0)=0$ and $\Phi(2t)\le C_\Phi\Phi(t)$. Let $R>0$, $A_R^+=\{R<\abs y<2R,\ y_n>0\}$, and let $W\in W^{1,1}(A_R^+)$ have zero trace on $\{y_n=0\}\cap\partial A_R^+$. Then
\[
\int_{A_R^+}\Phi\Big(\frac{\abs W}R\Big)\le C\int_{A_R^+}\Phi(\abs{\nabla W}),
\]
with $C$ depending only on $n$ and $C_\Phi$.
\end{lem}
\begin{proof}
Replacing $W$ by $W(R\,\cdot)/R$ we may assume $R=1$. Let $B^{n-1}$ be the unit ball of $\R^{n-1}$. The map
\[
(\varsigma,z)\longmapsto\varsigma\,\Big(\sin\big(\tfrac\pi2\abs z\big)\frac z{\abs z},\ \cos\big(\tfrac\pi2\abs z\big)\Big),\qquad(\varsigma,z)\in(1,2)\times B^{n-1},
\]
given by the radius and by geodesic polar coordinates on the half sphere, is bi-Lipschitz onto $A_1^+$, because $\frac2\pi\le\frac{\sin t}t\le1$ on $(0,\frac\pi2]$. It sends $(1,2)\times\partial B^{n-1}$ to the flat part of $\partial A_1^+$. Let $v(\varsigma,z)$ be the
function $W$ in these coordinates, extended by zero to $z\notin B^{n-1}$. Then $\abs{v(\varsigma,z)}\le\int_{-2}^0\abs{\partial_{z_1}v(\varsigma,z+se_1)}\,ds$, and by Jensen's inequality
\[
\Phi(\abs{v(\varsigma,z)})\le\frac12\int_{-2}^0\Phi\big(2\abs{\partial_{z_1}v(\varsigma,z+se_1)}\big)\,ds .
\]
Integrating in $(\varsigma,z)$ and using the doubling property of $\Phi$ we obtain the inequality for $v$, and hence for $W$.
\end{proof}

We shall apply Lemma~\ref{l:poin} with $\Phi(t)=t^2$, with $\Phi(t)=t^p$ and, when $p<2$, with
\begin{equation}\label{e:Phi}
\Phi_p(t)=\begin{cases}t^2,&t\le1,\\[2pt] \frac2pt^p+1-\frac2p,&t\ge1,\end{cases}
\end{equation}
which is convex and satisfies $\Psi_p\le\Phi_p\le\frac2p\Psi_p$, where $\Psi_p(t)=\min\{t^2,t^p\}$.

The next lemma is the main technical tool of the paper. It says that cutting off a function in an annulus costs no more than the energy that the function has there. For $R>0$ let $A_R=\{R<\abs y<2R\}$ and $A_R^\pm=A_R\cap\{\pm y_n>0\}$.

\begin{lem}[Cutting off in an annulus]\label{l:annulus}
Let $0<d<1$, and let $\alpha,\beta\in\R$ be such that each of $\abs\alpha,\abs\beta$ is either $0$ or belongs to $[d,1/d]$. Let $R>0$, let $G\in L^\infty(A_R;\R^n)$ satisfy $\abs{G-\alpha e_n}\le\eps$ in $A_R^+$ and $\abs{G+\beta e_n}\le\eps$ in $A_R^-$, with $0\le\eps\le d/2$, and let $W\in W^{1,p}(A_R)$ have zero trace on $\{y_n=0\}$. Let $\chi$ be a Lipschitz function with $0\le\chi\le1$ and $\abs{\nabla\chi}\le2/R$, and let
\[
\e=(\abs G+\abs{\nabla W})^{p-2}\abs{\nabla W}^2 .
\]
Then, for $\eta=\nabla(\chi W)$ and for $\eta=\nabla((1-\chi)W)$,
\[
\int_{A_R}E(G,\eta)\,dy\le C\int_{A_R}\e\,dy+C\,\eps^p\,\abs{A_R},
\]
with $C$ depending only on $n$, $J$ and $d$.
\end{lem}
\begin{proof}
In both cases $\abs\eta\le\abs{\nabla W}+2\abs W/R$. Since $W$ vanishes on the flat part of the boundary, by Lemma~\ref{l:poin} and the doubling property,
\begin{equation}\label{e:Phieta}
\int_{A_R^\pm}\Phi(\abs\eta)\le C\int_{A_R^\pm}\Phi(\abs{\nabla W})
\end{equation}
for $\Phi(t)=t^2$, $\Phi(t)=t^p$ and, if $p<2$, for $\Phi=\Phi_p$, with $C$ depending only on $n$ and $J$. We argue in each half annulus separately. The slope in $A_R^+$ is $\alpha$ and the slope in $A_R^-$ is $\beta$, and we distinguish four cases.

\emph{Nonzero slope, $p\ge2$.} Here $\frac d2\le\abs G\le\frac2d$. By \eqref{e:E}, $E(G,\eta)\le C(\abs\eta^2+\abs\eta^p)$, while $\e\ge c(\abs{\nabla W}^2+\abs{\nabla W}^p)$. We use \eqref{e:Phieta} with $t^2$ and with $t^p$.

\emph{Nonzero slope, $p<2$.} Again $\frac d2\le\abs G\le\frac2d$. Now $(\abs G+t)^{p-2}t^2$ is comparable to $\min\{t^2,t^p\}=\Psi_p(t)$. Hence $E(G,\eta)\le C\Psi_p(\abs\eta)$ and $\e\ge c\Psi_p(\abs{\nabla W})$, and we use \eqref{e:Phieta} with $\Phi_p$, which is comparable to $\Psi_p$.

\emph{Zero slope, $p\ge2$.} Here $\abs G\le\eps$. By \eqref{e:E} and Young's inequality,
\[
E(G,\eta)\le C\big(\abs\eta^p+\abs G^{p-2}\abs\eta^2\big)\le C\abs\eta^p+C\eps^p,
\]
and $\e\ge\abs{\nabla W}^p$. We use \eqref{e:Phieta} with $t^p$.

\emph{Zero slope, $p<2$.} Here $\abs G\le\eps$ and $E(G,\eta)\le C\abs\eta^p$. If $\abs{\nabla W}\ge\abs G$ then $\e\ge c\abs{\nabla W}^p$, and otherwise $\abs{\nabla W}^p\le\eps^p$. So $\abs{\nabla W}^p\le C\e+\eps^p$, and we use \eqref{e:Phieta} with $t^p$.
\end{proof}

\section{The problem at a hole}\label{s:hole}

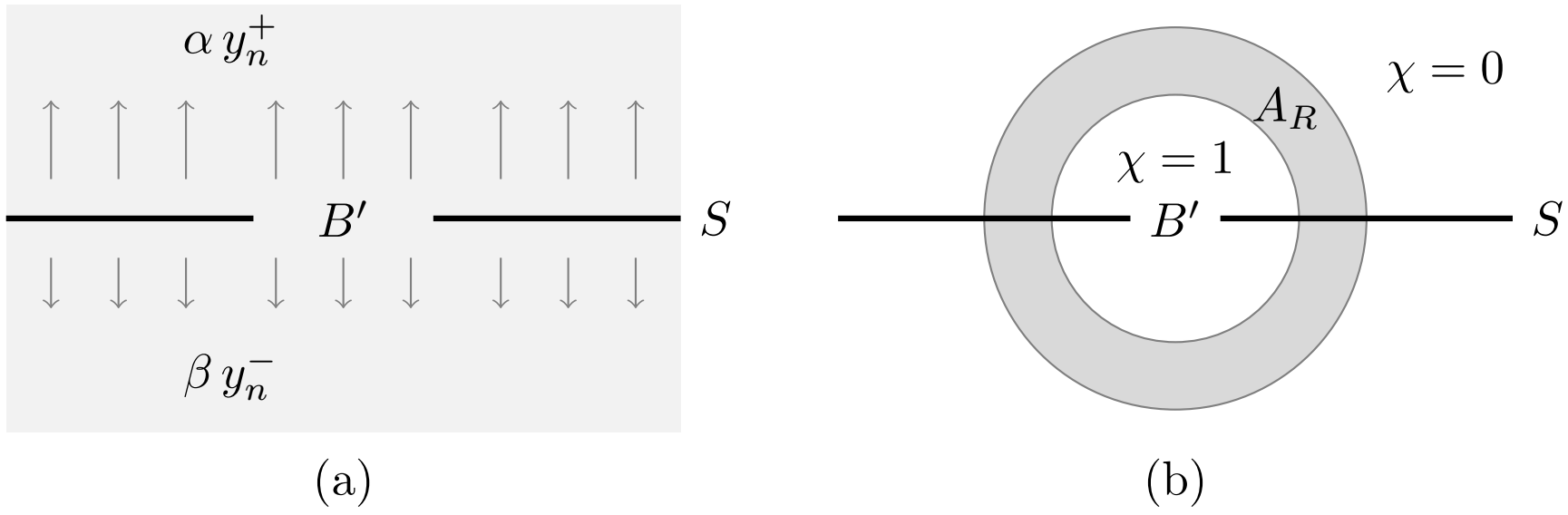
\begin{figure}[ht]
\centering
\begin{tikzpicture}[scale=0.82]
\begin{scope}
\fill[gray!10] (-3,-1.9) rectangle (3,1.9);
\foreach \x in {-2.6,-2,-1.4,-0.6,0,0.6,1.4,2,2.6} {\draw[->,gray] (\x,0.35)--(\x,1.05);\draw[->,gray] (\x,-0.35)--(\x,-0.8);}
\draw[very thick] (-3,0)--(-0.8,0) (0.8,0)--(3,0);
\node[above] at (-1,1.2) {\small$\alpha\,y_n^+$};
\node[below] at (-1,-1) {\small$\beta\,y_n^-$};
\node[right] at (3,0) {\small$S$};
\node at (0,0) {\small$B'$};
\node at (0,-2.35) {\small (a)};
\end{scope}
\begin{scope}[xshift=7.4cm]
\begin{scope}\clip (-3,-1.9) rectangle (3,1.9);
\fill[gray!30,even odd rule] (0,0) circle (1.7) (0,0) circle (1.1);\end{scope}
\draw[gray] (0,0) circle (1.1);\draw[gray] (0,0) circle (1.7);
\draw[very thick] (-3,0)--(-0.4,0) (0.4,0)--(3,0);
\node at (0,0.5) {\small$\chi=1$};
\node at (0.98,0.98) {\small$A_R$};
\node at (2.4,1.3) {\small$\chi=0$};
\node at (0,0) {\small$B'$};
\node[right] at (3,0) {\small$S$};
\node at (0,-2.35) {\small (b)};
\end{scope}
\end{tikzpicture}
\caption{(a) The problem at a hole. The wall $S$ separates two linear profiles, with slopes $\alpha$ and $\beta$, and $T(\alpha,\beta)$ is the energy released when the hole $B'$ is opened. (b) The cut-off in the annulus $A_R$, where the functions vanish on the wall; see Lemma~\ref{l:annulus}.}\label{f:hole}
\end{figure}

Let $B'=\{y\in\R^n:y_n=0,\ \abs{y'}<1\}$ be the \emph{hole}, $S=\{y_n=0\}\setminus B'$ the \emph{wall}, and $D=\R^n\setminus S$, which is a connected open set. Let $\W$ be the set of Lipschitz functions with compact support in $\R^n$ which vanish on $S$. For
$\alpha,\beta\in\R$ let
\[
\ell_{\alpha,\beta}(y)=\alpha\,y_n^++\beta\,y_n^-,
\]
so that $\alpha$ and $\beta$ are the inner normal derivatives of $\ell_{\alpha,\beta}$ on the two sides of the wall. For $w\in\W$ we define
\[
I(w;\alpha,\beta)=\int_{\{y_n\neq0\}}\big(\abs{\nabla\ell_{\alpha,\beta}+\nabla w}^p-\abs{\nabla\ell_{\alpha,\beta}}^p\big)\,dy,\qquad T(\alpha,\beta)=-\inf_{w\in\W}I(w;\alpha,\beta).
\]
See Figure~\ref{f:hole}(a). The integrand vanishes outside the support of $w$. Integrating by parts in each half space,
\begin{equation}\label{e:I}
I(w;\alpha,\beta)=\int E(\nabla\ell_{\alpha,\beta},\nabla w)\,dy-p\,\big(\J(\alpha)+\J(\beta)\big)\int_{B'}w\,dy' .
\end{equation}

\begin{lem}[The function $T$]\label{l:T}
\begin{enumerate}
\item[(a)] $0\le T(\alpha,\beta)<\infty$. Moreover $T(s\alpha,s\beta)=\abs s^pT(\alpha,\beta)$ for $s\in\R$, and $T(\alpha,\beta)=T(\beta,\alpha)$. For a hole of radius $R$ the corresponding infimum is $-R^nT(\alpha,\beta)$.
\item[(b)] $T(\alpha,-\alpha)=0$, and $T(\alpha,\beta)>0$ if $\beta\neq-\alpha$.
\item[(c)] There is a function $U=\ell_{\alpha,\beta}+W_0\in W^{1,p}_{loc}(\R^n)$ such that every minimizing sequence $(w_k)\subset\W$ for $I(\cdot\,;\alpha,\beta)$ satisfies $w_k\to W_0$ and $\nabla w_k\to\nabla W_0$ in $L^p_{loc}(\R^n)$. The function $U$ is
$p$-harmonic in $D$, has zero trace on $S$, and is not identically zero if $(\alpha,\beta)\neq(0,0)$.
\end{enumerate}
\end{lem}
\begin{proof}
(a) Taking $w=0$ we get $T\ge0$. By Lemma~\ref{l:trace}, \eqref{e:EM} and Young's inequality (recall that $p>1$), the last term of \eqref{e:I} is bounded by $\frac12\int E(\nabla\ell_{\alpha,\beta},\nabla w)+C(\alpha,\beta)$, so
\begin{equation}\label{e:coer}
I(w;\alpha,\beta)\ge\frac12\int E(\nabla\ell_{\alpha,\beta},\nabla w)\,dy-C(\alpha,\beta),
\end{equation}
and $T<\infty$. The homogeneity follows replacing $w$ by $sw$, the symmetry from the reflection $y_n\mapsto-y_n$, and the statement on the radius replacing $w$ by $R\,w(\cdot/R)$. 

(b) If $\beta=-\alpha$ the last term of \eqref{e:I} vanishes and $I\ge0$. If $\beta\neq-\alpha$ then $\J(\alpha)+\J(\beta)\neq0$; we take $w=sw_0$ with $\int_{B'}w_0\neq0$. By \eqref{e:E} the first term of \eqref{e:I} is $O(\abs s^{\min\{2,p\}})$, while the second one is
linear in $s$, so $I(sw_0;\alpha,\beta)<0$ for a suitable small $s$.

(c) Let $\xi_k=\nabla\ell_{\alpha,\beta}+\nabla w_k$. Since $I$ is convex in $w$ and $I\ge-T$, we have $I(w_k)+I(w_j)-2I(\frac{w_k+w_j}2)\to0$ as $k,j\to\infty$, and by \eqref{e:uc}
\[
\int(\abs{\xi_k}+\abs{\xi_j})^{p-2}\abs{\xi_k-\xi_j}^2\,dy\longrightarrow0 .
\]
By \eqref{e:coer} and \eqref{e:EM} the sequence $(\xi_k)$ is bounded in $L^p_{loc}$, and therefore (using Hölder's inequality if $p<2$) it is a Cauchy sequence in $L^p_{loc}$. Since the functions $w_k$ vanish on $S$, by the Poincaré inequality in half balls $(w_k)$ is also a
Cauchy sequence in $L^p_{loc}$. The limit does not depend on the minimizing sequence, because the sequence obtained by alternating two minimizing sequences is again minimizing. If $\zeta\in\W$, from $I(w_k+\zeta)\ge I(w_k)-o(1)$ we obtain in the limit
$\int(\abs{\nabla U+\nabla\zeta}^p-\abs{\nabla U}^p)\ge0$, so $U$ is $p$-harmonic in $D$. Finally, if $U\equiv0$ and, say, $\alpha\neq0$, then $\nabla W_0=-\alpha e_n$ in $\{y_n>0\}$, where $E(\alpha e_n,-\alpha e_n)=(p-1)\abs\alpha^p>0$. Thus
$\int E(\nabla\ell_{\alpha,\beta},\nabla W_0)=\infty$, which contradicts \eqref{e:coer} and Fatou's lemma.
\end{proof}

The functions $\chi W$ which appear when we cut off are not Lipschitz, so we need the following lemma.

\begin{lem}[Admissible functions]\label{l:dens}
Let $v\in W^{1,p}(\R^n)$ have compact support and zero trace on $S$. Then $v$ is a limit in $W^{1,p}(\R^n)$ of functions of $\W$ with supports in a fixed ball. In particular, $I(v;\alpha,\beta)\ge-T(\alpha,\beta)$.
\end{lem}
\begin{proof}
For $t>1$ let $v_t(y)=v(ty)$. Then $v_t\to v$ in $W^{1,p}$ as $t\downarrow1$, so it is enough to approximate $v_t$. Its trace on $\{y_n=0\}$ vanishes if $\abs{y'}\ge1/t$. Let $1/t<t_1<t_2<1$ and let $\psi=\psi(y')$ be a smooth function with $\psi=1$ if $\abs{y'}\le t_1$ and $\psi=0$ if $\abs{y'}\ge t_2$. The mollifications of $\psi v_t$ vanish if $\abs{y'}\ge1$, so they belong to $\W$. The function $(1-\psi)v_t$ has zero trace on the whole hyperplane $\{y_n=0\}$. So its restriction to each half space belongs to $W^{1,p}_0$ of the half space, and it is a limit of functions of $C^\infty_c(\R^n\setminus\{y_n=0\})\subset\W$. The last statement follows because $I(\cdot\,;\alpha,\beta)$ is continuous in $W^{1,p}$ for functions with supports in a fixed ball.
\end{proof}

\begin{lem}[Continuity of $T$]\label{l:Tcont}
The function $(p,\alpha,\beta)\mapsto T_p(\alpha,\beta)$ is continuous in $(1,\infty)\times\R^2$.
\end{lem}
\begin{proof}
For fixed $w\in\W$ the number $I_p(w;\alpha,\beta)$ is continuous in $(p,\alpha,\beta)$, so $T=\sup_w(-I(w;\cdot))$ is lower semicontinuous. Let $(p_k,\alpha_k,\beta_k)\to(p,\alpha,\beta)$. We have to show that the upper limit of $T_{p_k}(\alpha_k,\beta_k)$ is at most $T_p(\alpha,\beta)$. We write $\ell_k=\ell_{\alpha_k,\beta_k}$, $\ell=\ell_{\alpha,\beta}$ and $E_p$ for the function $E$ with exponent $p$. The constants depend on a compact interval $J$ which contains all the exponents. Passing to a subsequence, we may assume that $T_{p_k}(\alpha_k,\beta_k)$ converges to its upper limit.

Let $w_k\in\W$ be such that
\[
I_{p_k}(w_k;\alpha_k,\beta_k)\le-T_{p_k}(\alpha_k,\beta_k)+\tfrac1k\le\tfrac1k .
\]
By \eqref{e:coer}, the integrals $\int E_{p_k}(\nabla\ell_k,\nabla w_k)$ are bounded. By \eqref{e:EM}, by the Poincaré inequality in half balls and by H\"older's inequality, $(w_k)$ is bounded in $W^{1,s}(B_R)$ for all $R>1$ and $s<p$. Passing to a subsequence, $w_k\to W_0$ weakly in $W^{1,s}_{loc}(\R^n)$ for every $s<p$. The function $W_0$ has zero trace on $S$, and $\int_{B'}w_k\to\int_{B'}W_0$ by the compactness of the trace. We also have
\begin{equation}\label{e:lsc}
\int E_p(\nabla\ell,\nabla W_0)\,dy\le\liminf_{k\to\infty}\int E_{p_k}(\nabla\ell_k,\nabla w_k)\,dy\le C .
\end{equation}
To see this, let $D_m=\{\abs y<m,\ y_n\ne0,\ \abs{\nabla W_0}<m\}$. Since $E_{p_k}(\nabla\ell_k,\cdot)$ is nonnegative and convex, the integral on the right is at least
\[
\int_{D_m}E_{p_k}(\nabla\ell_k,\nabla W_0)+\int_{D_m}\partial_\eta E_{p_k}(\nabla\ell_k,\nabla W_0)\cdot(\nabla w_k-\nabla W_0),
\]
where $\partial_\eta E_{p_k}(\nabla\ell_k,\nabla W_0)\to\partial_\eta E_p(\nabla\ell,\nabla W_0)$ uniformly in $D_m$. By the weak convergence, in the limit we get $\int_{D_m}E_p(\nabla\ell,\nabla W_0)$, and we let $m\to\infty$. By \eqref{e:lsc} and \eqref{e:EM}, $W_0\in W^{1,p}_{loc}(\R^n)$. If we define $I_p(W_0;\alpha,\beta)$ by \eqref{e:I}, we have obtained
\[
-\limsup_{k\to\infty}T_{p_k}(\alpha_k,\beta_k)\ge I_p(W_0;\alpha,\beta).
\]

It remains to see that $I_p(W_0;\alpha,\beta)\ge-T_p(\alpha,\beta)$. For $R=2^i$, $i\ge1$, let $\chi_R$ be a cut-off function with $\chi_R=1$ in $B_R$, $\chi_R=0$ outside $B_{2R}$ and $\abs{\nabla\chi_R}\le2/R$. By Lemma~\ref{l:dens}, $I_p(\chi_RW_0;\alpha,\beta)\ge-T_p(\alpha,\beta)$. On the other hand, by \eqref{e:I} and by Lemma~\ref{l:annulus} with $G=\nabla\ell$ and $\eps=0$, and by \eqref{e:E},
\[
I_p(\chi_RW_0;\alpha,\beta)-I_p(W_0;\alpha,\beta)\le\int_{A_R}E_p\big(\nabla\ell,\nabla(\chi_RW_0)\big)\le C\int_{A_R}E_p(\nabla\ell,\nabla W_0),
\]
and the last integral tends to zero as $R\to\infty$ by \eqref{e:lsc}.
\end{proof}

For $p=2$ the problem is linear and $T(\alpha,\beta)=c\,(\alpha+\beta)^2$. The following inequality is the place where $p\neq2$ enters.

\begin{prop}[Clarkson's inequality at a hole]\label{p:clark}
Let $p\neq2$ and $\alpha\beta\neq0$. Then
\[
T(\alpha,\beta)+T(\alpha,-\beta)\ \begin{cases}>2T(\alpha,0)+2T(0,\beta)&\text{if }1<p<2,\\[2pt] <2T(\alpha,0)+2T(0,\beta)&\text{if }p>2.\end{cases}
\]
\end{prop}
\begin{proof}
By the symmetries of $T$ we may assume $\alpha,\beta>0$. The gradients of $\ell_{\alpha,0}$ and $\ell_{0,\beta}$ have disjoint supports, so $\abs{\nabla\ell_{\alpha,\pm\beta}}^p=\abs{\nabla\ell_{\alpha,0}}^p+\abs{\nabla\ell_{0,\beta}}^p$. Let $w_1,w_2\in\W$ and
\[
x=\nabla(\ell_{\alpha,0}+w_1),\qquad y=\nabla(\ell_{0,\beta}+w_2),
\]
so that $x+y=\nabla(\ell_{\alpha,\beta}+w_1+w_2)$ and $x-y=\nabla(\ell_{\alpha,-\beta}+w_1-w_2)$. By Lemma~\ref{l:clarkson} and \eqref{e:Gamma},
\begin{equation}\label{e:sum}
I(w_1+w_2;\alpha,\beta)+I(w_1-w_2;\alpha,-\beta)=2I(w_1;\alpha,0)+2I(w_2;0,\beta)\mp\int\Gamma(x,y)\,dy,
\end{equation}
with the sign $-$ if $p<2$ and the sign $+$ if $p>2$.

\emph{Claim.} Let $(w_1^k)$ and $(w_2^k)$ be minimizing sequences for $I(\cdot\,;\alpha,0)$ and $I(\cdot\,;0,\beta)$ respectively, and let $x^k,y^k$ be the corresponding gradients. Then
\[
\liminf_{k\to\infty}\int\Gamma(x^k,y^k)\,dy>0 .
\]
Let $U_1$ and $U_2$ be the limits given by Lemma~\ref{l:T}(c), which do not depend on the sequences. We first show that $U_1\ge0$; the proof for $U_2$ is the same. Let $\tilde w^k=\abs{\ell_{\alpha,0}+w_1^k}-\ell_{\alpha,0}$. Since $\ell_{\alpha,0}\ge0$, the function
$\tilde w^k$ vanishes wherever $w_1^k$ does, so $\tilde w^k\in\W$. Moreover $\abs{\nabla(\ell_{\alpha,0}+\tilde w^k)}=\abs{\nabla(\ell_{\alpha,0}+w_1^k)}$ almost everywhere, so $(\tilde w^k)$ is also a minimizing sequence. Hence
$\ell_{\alpha,0}+\tilde w^k=\abs{\ell_{\alpha,0}+w_1^k}$ converges in $L^p_{loc}$ both to $U_1$, by Lemma~\ref{l:T}(c), and to $\abs{U_1}$. Thus $U_1=\abs{U_1}\ge0$.

By Lemma~\ref{l:T}(c), $U_1$ and $U_2$ are nonnegative, nontrivial, $p$-harmonic functions in the connected set $D$. They are locally bounded \cite{Ser}, hence of class $C^1$ in $D$ by (C2), and by (C3) they are positive in $D$. Let $y_0$ be a point of the wall with $\abs{y_0'}>1$. Near $y_0$ both functions vanish on the
wall, and by odd reflection and (C2) they are of class $C^1$ up to the wall from the side $\{y_n>0\}$. By Hopf's lemma (C3), $\partial_nU_1(y_0)>0$ and $\partial_nU_2(y_0)>0$. Hence $\nabla U_1\neq0\neq\nabla U_2$ in a nonempty open set, and
$\int\Gamma(\nabla U_1,\nabla U_2)>0$. Every subsequence has a further subsequence along which $x^k\to\nabla U_1$ and $y^k\to\nabla U_2$ almost everywhere, and the claim follows from Fatou's lemma.

\emph{The case $p<2$.} We apply \eqref{e:sum} to the sequences of the claim. The left-hand side is at least $-T(\alpha,\beta)-T(\alpha,-\beta)$, while the upper limit of the right-hand side is strictly less than $-2T(\alpha,0)-2T(0,\beta)$.

\emph{The case $p>2$.} Let $(v_\pm^k)$ be minimizing sequences for $I(\cdot\,;\alpha,\pm\beta)$, and let $w_1^k=\frac12(v_+^k+v_-^k)$, $w_2^k=\frac12(v_+^k-v_-^k)$. The left-hand side of \eqref{e:sum} tends to $-T(\alpha,\beta)-T(\alpha,-\beta)$, and the right-hand side is at
least $-2T(\alpha,0)-2T(0,\beta)+\int\Gamma(x^k,y^k)$. This gives the inequality with $\le$. If equality held, then $(w_1^k)$ and $(w_2^k)$ would be minimizing sequences for $I(\cdot\,;\alpha,0)$ and $I(\cdot\,;0,\beta)$ with $\int\Gamma(x^k,y^k)\to0$, which contradicts the
claim.
\end{proof}

\section{The domain and the reduced function}\label{s:domain}

Let $\omega=(0,1)^{n-2}$ (this factor is omitted if $n=2$), and let
\[
Q_1=(-1,0)\times(-1,0)\times\omega,\qquad Q_2=(0,1)\times(-1,0)\times\omega,\qquad Q_3=\big(-\tfrac12,\tfrac12\big)\times(0,1)\times\omega .
\]
These are three translates of the unit cube, placed as bricks. Hence they have the same first eigenvalue for \emph{every} $p$, which we denote by $\lam=\lam(p)$, and their positive first eigenfunctions $\varphi_1,\varphi_2,\varphi_3$, with $\int\varphi_i^p=1$ and extended by zero, are translates of each other. We also need two small cells,
\[
Q_4=\big(-1,-\tfrac12\big)\times\big(-\tfrac32,-1\big)\times\omega,\qquad Q_5=\big(\tfrac12,1\big)\times\big(-\tfrac32,-1\big)\times\omega .
\]
The reflection $\sigma(x_1,x')=(-x_1,x')$ exchanges $Q_1$ and $Q_2$, and $Q_4$ and $Q_5$, and it leaves $Q_3$ invariant. The cells $Q_4$ and $Q_5$ are strictly contained in translates of $Q_1$, so $\lambda_1(p;Q_4)=\lambda_1(p;Q_5)>\lam(p)$. We say that they are \emph{not resonant}.

We now open five holes, which are relatively open discs in the walls. Let $\omega_0$ be the centre of $\omega$ and let $r>0$ be small.
\begin{itemize}
\item $H_{13}$ and $H_{23}=\sigma(H_{13})$ have radius $r$ and centres $(\mp\frac14,0,\omega_0)$.
\item $H_{14}$ and $H_{25}=\sigma(H_{14})$ have radius $\rho r$ and centres $(\mp\frac34,-1,\omega_0)$.
\item $H_{12}$ has radius $Kr$ and centre $(0,-\frac12,\omega_0)$.
\end{itemize}
For $r$ small the closed discs are disjoint, and $H_{ij}$ is contained in the relative interior of the common face of $Q_i$ and $Q_j$. The numbers $\rho,K>0$ are the parameters of the construction. We set
\[
\Om_r=\bigcup_{i=1}^5Q_i\cup H_{12}\cup H_{13}\cup H_{23}\cup H_{14}\cup H_{25},
\]
which is a bounded domain, invariant under $\sigma$; see Figure~\ref{f:dom}. For a hole $H$ we denote by $z_H$ its centre, by $r_H$ its radius and by $\kappa_H=r_H/r\in\{1,\rho,K\}$.

Let $q=q(p)$ be the inner normal derivative of $\varphi_1$ at the centre of $H_{13}$, and let $q'=q'(p)$ be the one at the centre of $H_{12}$. They are positive by Hopf's lemma. By uniqueness, the first eigenfunction of a cube is invariant under the symmetries of the cube. Hence $q$ is also the inner normal derivative of $\varphi_3$ at the centre of $H_{13}$ and of $\varphi_1$ at the centre of $H_{14}$, because the three points are, in their respective cubes, on faces where the variable $x_1$ is free, at distance $\frac14$ from an end in this variable and centred in the other ones. This is why the holes were placed there. The same holds on the other side by the symmetry with respect to $\sigma$.

For $a\in\R^3$, the \emph{slopes} of $\sum_{i=1}^3a_i\varphi_i$ at the holes are
\begin{equation}\label{e:slopes}
\begin{gathered}
s_{12}(a)=(q'a_1,q'a_2),\qquad s_{13}(a)=(qa_1,qa_3),\qquad s_{23}(a)=(qa_2,qa_3),\\
s_{14}(a)=(qa_1,0),\qquad s_{25}(a)=(qa_2,0).
\end{gathered}
\end{equation}
Let
\begin{equation}\label{e:F}
P_p(a)=\sum_{i=1}^3\abs{a_i}^p,\qquad F_p(a)=-\sum_H\kappa_H^n\,T_p(s_H(a)),\qquad\tau_p=T_p(q,0)>0 .
\end{equation}
That is, by the homogeneity of $T_p$,
\[
F_p(a)=-K^n\,T_p(q'a_1,q'a_2)-T_p(qa_1,qa_3)-T_p(qa_2,qa_3)-\rho^n\tau_p\big(\abs{a_1}^p+\abs{a_2}^p\big).
\]
The function $F_p$ is even and homogeneous of degree $p$. Since $T_p(q',-q')=0$, we have
\begin{equation}\label{e:oddlevel}
F_p(1,-1,0)=-2(1+\rho^n)\tau_p=-\tau_p^*\,P_p(1,-1,0),\qquad\text{where }\ \tau_p^*=(1+\rho^n)\tau_p .
\end{equation}

\begin{lem}[Continuity in $p$]\label{l:cont}
The functions $\lam$, $q$ and $q'$ are continuous in $(1,\infty)$, and so are the functions $(p,a)\mapsto F_p(a),P_p(a)$ in $(1,\infty)\times\R^3$. Moreover, if $p_k\to p$ then $\varphi_i^{(p_k)}\to\varphi_i^{(p)}$ in $C^1(\overline{Q_i})$.
\end{lem}
\begin{proof}
Let $Q$ be a box, let $p_k\to p$ and let $\varphi_k$ be the normalized positive first eigenfunction of $Q$ for the exponent $p_k$. For every $\psi\in C^\infty_c(Q)\setminus\{0\}$ we have $\limsup\lambda_1(p_k;Q)\le\lim R_{p_k}(\psi)=R_p(\psi)$, so $\limsup\lambda_1(p_k;Q)\le\lambda_1(p;Q)$. By (C1) and Lemma~\ref{l:box} the functions $\varphi_k$ are bounded in $C^{1,\beta}(\overline Q)$, and by the Arzelà--Ascoli theorem a subsequence converges in $C^1(\overline Q)$ to a function $\varphi\ge0$ which vanishes on $\partial Q$, with $\int_Q\varphi^p=1$ and $\int_Q\abs{\nabla\varphi}^p=\lim\lambda_1(p_k;Q)\le\lambda_1(p;Q)$. Hence $\varphi$ is the normalized positive first eigenfunction for the exponent $p$ and $\lambda_1(p_k;Q)\to\lambda_1(p;Q)$. Since the limit does not depend on the subsequence, the whole sequence converges. This gives the statements on $\lam$ and on the slopes, and the continuity of $F_p$ follows from Lemma~\ref{l:Tcont}.
\end{proof}

Let
\begin{equation}\label{e:theta}
\Theta(p)=\frac{T_p(1,1)}{T_p(1,0)},\qquad\text{so that}\qquad\Theta(p)>4\ \text{ if }p<2,\qquad\Theta(p)<4\ \text{ if }p>2,
\end{equation}
by Proposition~\ref{p:clark} with $\alpha=\beta=1$, since $T_p(1,-1)=0$ and $T_p(0,1)=T_p(1,0)$.

\begin{lem}[Choice of the parameters]\label{l:param}
Let $J$ be a nonempty compact subset of $(1,2)$ or of $(2,\infty)$, and let $e=(1,1,0)$. Let
\begin{itemize}
\item $M=(0,0,1)$ and $m=(1,-1,1)$ if $J\subset(1,2)$;
\item $M=(1,-1,1)$ and $m=(0,0,1)$ if $J\subset(2,\infty)$.
\end{itemize}
There are $\rho>0$ and $K>0$ such that, for every $p\in J$,
\begin{enumerate}
\item[(i)] $F_p(M)>-\tau_p^*P_p(M)$;
\item[(ii)] $F_p(a)<-\tau_p^*P_p(a)$ for every $a\in\spn\{m,e\}\setminus\{0\}$.
\end{enumerate}
\end{lem}
\begin{proof}
We have $T_p(q,q)=\Theta(p)\tau_p$ and $T_p(-q,q)=0$, so the definition of $F_p$ gives
\begin{equation}\label{e:levels}
\begin{aligned}
F_p(0,0,1)+\tau_p^*P_p(0,0,1)&=-2\tau_p+(1+\rho^n)\tau_p=(\rho^n-1)\,\tau_p,\\
F_p(1,-1,1)+\tau_p^*P_p(1,-1,1)&=-\Theta(p)\tau_p-2\rho^n\tau_p+3(1+\rho^n)\tau_p=\big(\rho^n-1+4-\Theta(p)\big)\,\tau_p,
\end{aligned}
\end{equation}
for every $K$. Let $g=\min_J\abs{\Theta-4}$, which is positive because $\Theta$ is continuous by Lemma~\ref{l:Tcont}. We choose
\begin{equation}\label{e:rho}
\rho^n=1+\tfrac g2\quad\text{if }J\subset(1,2),\qquad\rho^n=1-\tfrac12\min\{1,g\}\quad\text{if }J\subset(2,\infty).
\end{equation}
If $J\subset(1,2)$, the first number in \eqref{e:levels} is positive and the second one is at most $(\frac g2-g)\tau_p<0$. If $J\subset(2,\infty)$, the first one is negative and the second one is at least $(g-\frac g2)\tau_p>0$. In both cases we have (i), and also
\begin{equation}\label{e:m}
F_p(m)+\tau_p^*P_p(m)<0\qquad\text{for every }p\in J .
\end{equation}
For (ii), by homogeneity it is enough to consider the compact set $\Cc=\{sm+te:s^2+t^2=1\}$. For $a=sm+te$ we have $a_1+a_2=2t$. If $t\ne0$ then $a_2\ne-a_1$, so $T_p(q'a_1,q'a_2)>0$ by Lemma~\ref{l:T}(b), and $F_p(a)+\tau_p^*P_p(a)\to-\infty$ as $K\to\infty$. If $t=0$ then $a=\pm m$, and we have \eqref{e:m} for every $K$. Therefore the sets
\[
\{(p,a)\in J\times\Cc:\ F_p(a)+\tau_p^*P_p(a)\ge0\},
\]
which are compact by Lemma~\ref{l:cont} and decrease as $K$ increases, have empty intersection. Hence one of them is empty.
\end{proof}

From now on $J$, $m$, $M$, $\rho$ and $K$ are as in Lemma~\ref{l:param}, and
\begin{equation}\label{e:C}
\Cc=\{sm+te:s^2+t^2=1\},\qquad c_2(p)=\max_{a\in\Cc}\frac{F_p(a)}{P_p(a)},\qquad c_3(p)=\frac{F_p(M)}{P_p(M)} .
\end{equation}
The set $\Cc$ is homeomorphic to a circle by an odd homeomorphism, so $\gamma(\Cc)=2$ by (G3). The functions $c_2$, $c_3$ and $\tau_p^*$ are continuous in $J$ and $c_2(p)<-\tau_p^*<c_3(p)$. Hence there is $g_0>0$ such that
\begin{equation}\label{e:gapJ}
c_2(p)+g_0\le-\tau_p^*\le c_3(p)-g_0\qquad\text{for every }p\in J .
\end{equation}

\begin{figure}[ht]
\centering
\begin{tikzpicture}
\begin{scope}[xshift=0cm]
\fill[pattern=north east lines,pattern color=gray!60] (0,2.6) rectangle (3,2.95);\fill[pattern=north east lines,pattern color=gray!60] (0,0.05) rectangle (3,0.4);
\draw[densely dashed] (0,3.9)--(3,3.9) node[right] {\small$\lam$};\draw[thick] (0,2.6)--(3,2.6) node[right] {\small$\lam+c_3r^n$};\draw[very thick] (0,1.5)--(3,1.5) node[right] {\small$\mu_r$};\draw[thick] (0,0.4)--(3,0.4) node[right] {\small$\lam+c_2r^n$};
\begin{scope}[shift={(-0.6,2.6)},scale=0.36]\draw[fill=white] (-1,-1) rectangle (0,0);\draw[fill=white] (0,-1) rectangle (1,0);\draw[fill=gray!55] (-0.5,0) rectangle (0.5,1);\node at (-0.5,-0.5) {\tiny$0$};\node at (0.5,-0.5) {\tiny$0$};\node at (0,0.5) {\tiny$+$};\end{scope}
\begin{scope}[shift={(-0.6,1.5)},scale=0.36]\draw[fill=gray!55] (-1,-1) rectangle (0,0);\draw[fill=gray!18] (0,-1) rectangle (1,0);\draw[fill=white] (-0.5,0) rectangle (0.5,1);\node at (-0.5,-0.5) {\tiny$+$};\node at (0.5,-0.5) {\tiny$-$};\node at (0,0.5) {\tiny$0$};\end{scope}
\begin{scope}[shift={(-0.6,0.4)},scale=0.36]\draw[fill=gray!55] (-1,-1) rectangle (0,0);\draw[fill=gray!18] (0,-1) rectangle (1,0);\draw[fill=gray!55] (-0.5,0) rectangle (0.5,1);\node at (-0.5,-0.5) {\tiny$+$};\node at (0.5,-0.5) {\tiny$-$};\node at (0,0.5) {\tiny$+$};\end{scope}
\node[above] at (1.5,2.92) {\scriptsize$\lambda_3(\Om_r)$ is above};\node[below] at (1.5,0.08) {\scriptsize$\lambda_2(\Om_r)$ is below};\node at (1.2,-0.85) {\small $p<2$};\end{scope}
\begin{scope}[xshift=7.2cm]
\fill[pattern=north east lines,pattern color=gray!60] (0,2.6) rectangle (3,2.95);\fill[pattern=north east lines,pattern color=gray!60] (0,0.05) rectangle (3,0.4);
\draw[densely dashed] (0,3.9)--(3,3.9) node[right] {\small$\lam$};\draw[thick] (0,2.6)--(3,2.6) node[right] {\small$\lam+c_3r^n$};\draw[very thick] (0,1.5)--(3,1.5) node[right] {\small$\mu_r$};\draw[thick] (0,0.4)--(3,0.4) node[right] {\small$\lam+c_2r^n$};
\begin{scope}[shift={(-0.6,2.6)},scale=0.36]\draw[fill=gray!55] (-1,-1) rectangle (0,0);\draw[fill=gray!18] (0,-1) rectangle (1,0);\draw[fill=gray!55] (-0.5,0) rectangle (0.5,1);\node at (-0.5,-0.5) {\tiny$+$};\node at (0.5,-0.5) {\tiny$-$};\node at (0,0.5) {\tiny$+$};\end{scope}
\begin{scope}[shift={(-0.6,1.5)},scale=0.36]\draw[fill=gray!55] (-1,-1) rectangle (0,0);\draw[fill=gray!18] (0,-1) rectangle (1,0);\draw[fill=white] (-0.5,0) rectangle (0.5,1);\node at (-0.5,-0.5) {\tiny$+$};\node at (0.5,-0.5) {\tiny$-$};\node at (0,0.5) {\tiny$0$};\end{scope}
\begin{scope}[shift={(-0.6,0.4)},scale=0.36]\draw[fill=white] (-1,-1) rectangle (0,0);\draw[fill=white] (0,-1) rectangle (1,0);\draw[fill=gray!55] (-0.5,0) rectangle (0.5,1);\node at (-0.5,-0.5) {\tiny$0$};\node at (0.5,-0.5) {\tiny$0$};\node at (0,0.5) {\tiny$+$};\end{scope}
\node[above] at (1.5,2.92) {\scriptsize$\lambda_3(\Om_r)$ is above};\node[below] at (1.5,0.08) {\scriptsize$\lambda_2(\Om_r)$ is below};\node at (1.2,-0.85) {\small $p>2$};\end{scope}
\end{tikzpicture}
\caption{The levels to first order (not to scale). The small pictures show the signs of $a=(a_1,a_2,a_3)$ in the cells $Q_1$, $Q_2$ and $Q_3$: the vector $M$ above, the odd vector $(1,-1,0)$ in the middle, and the vector $m$ below, whose level is at most $\lam+c_2r^n$. The roles of $(0,0,1)$ and $(1,-1,1)$ are interchanged when $p$ crosses $2$.}\label{f:levels}
\end{figure}
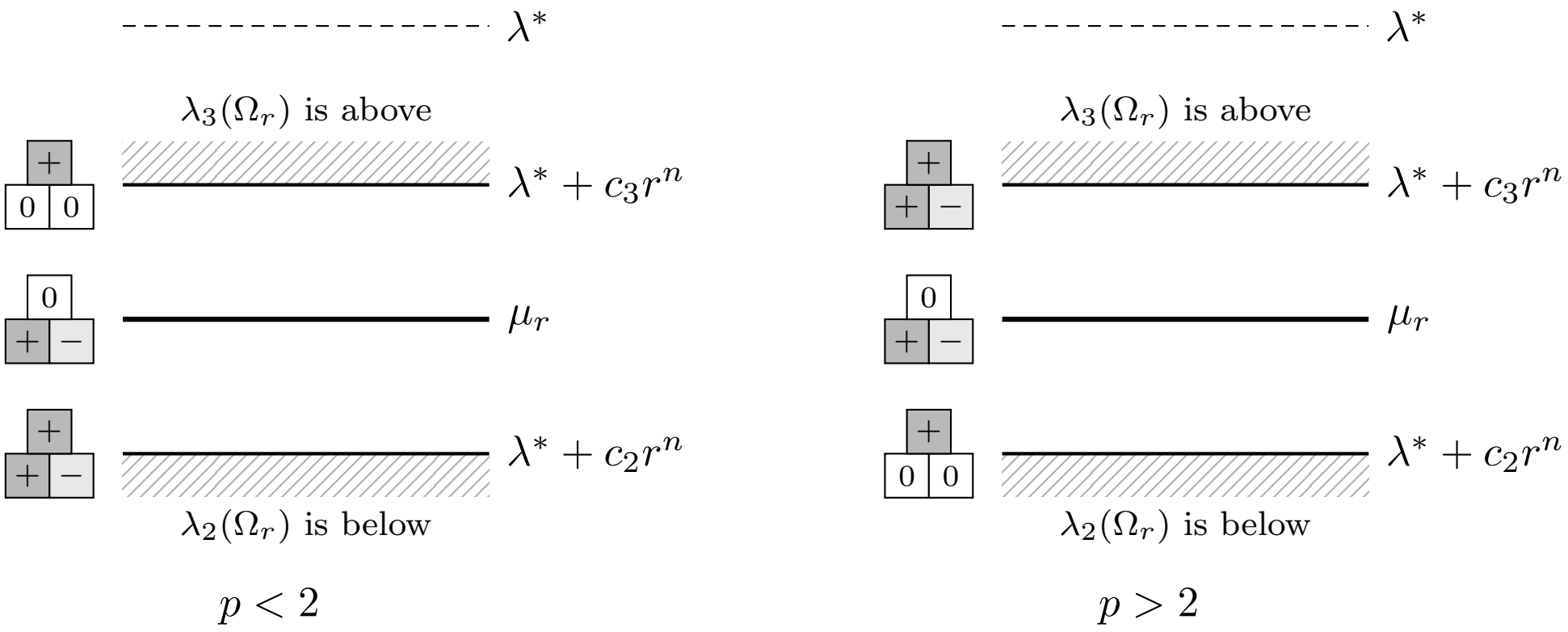

The position of these levels is shown in Figure~\ref{f:levels}, where $\mu_r$ is the eigenvalue of the odd eigenfunction.

\begin{rem}[The size of $\Theta$]\label{r:theta}
If $p>2$ and $\Theta(p)<3$, then \eqref{e:levels} allows us to take $\rho=0$. That is, for such an exponent three equal cubes and three holes are enough, without the small cells. We computed $\Theta$ numerically for $n=2$, with finite elements, in several meshes and with two different codes, and we obtained
\[
\Theta(1.5)\approx10.0,\qquad\Theta(2.5)\approx2.90,\qquad\Theta(3)\approx2.51,\qquad\Theta(4)\approx2.23,
\]
while $\Theta(2)=4$ exactly. The value $3$ seems to be attained for $p$ slightly larger than $2.4$. So, for $p>2$, the small cells seem to be needed only when $p$ is close to $2$. These computations are not used in the proofs.
\end{rem}

\section{The asymptotic bounds}\label{s:asym}

We use the notation of Section~\ref{s:domain}. The three lemmas of this section do not use the choice of the parameters: they hold for arbitrary $\rho,K>0$ and for every compact set $J\subset(1,\infty)$. In this section the constants $C$ may also depend on $\rho$, $K$, $M$ and $\Cc'$. The bounds are uniform for $p\in J$, and this is what gives one domain for all of $J$.

\begin{lem}[Upper bound]\label{l:sup}
Let $\Cc'\subset\R^3\setminus\{0\}$ be compact and symmetric. For every $\theta>0$ there is $r_\theta>0$ such that, for $p\in J$ and $0<r<r_\theta$, there is a continuous odd map $a\mapsto u_a$, which depends on $p$ and $r$, from $\Cc'$ into $W^{1,p}_0(\Om_r)\setminus\{0\}$ with
\[
\max_{a\in\Cc'}R_p(u_a)\le\lam(p)+r^n\Big(\max_{\Cc'}\frac{F_p}{P_p}+\theta\Big).
\]
In particular, if $\gamma(\Cc')\ge k$ then $\lambda_k(p;\Om_r)$ is bounded by the right-hand side.
\end{lem}
\begin{proof}
Let $\theta'>0$. Given $(\bar p,\bar a)\in J\times\Cc'$ we choose, for each hole $H$, a function $w\in\W$ with $I_{\bar p}(w;s_H(\bar a))\le-T_{\bar p}(s_H(\bar a))+\theta'$. For fixed $w$ both sides are continuous in $(p,a)$, by Lemmas~\ref{l:Tcont} and~\ref{l:cont}. So the same holds with $2\theta'$ in place of $\theta'$ in a neighbourhood of $(\bar p,\bar a)$ in $J\times\Cc'$. We take a finite covering of $J\times\Cc'$ by such neighbourhoods which is invariant under $(p,a)\mapsto(p,-a)$, the functions associated with the neighbourhood of $(\bar p,-\bar a)$ being $-w$, and a subordinate partition of unity $(\chi_j)$ which is symmetric as well. The functions $w^H_{p,a}=\sum_j\chi_j(p,a)w^H_j$ are continuous in $(p,a)$ and odd in $a$. Since $I_p$ is convex in $w$,
\begin{equation}\label{e:convex}
\sum_H\kappa_H^n\,I_p\big(w^H_{p,a};s_H(a)\big)\le F_p(a)+C\theta'\qquad(p\in J,\ a\in\Cc'),
\end{equation}
with $C$ independent of $\theta'$. Let
\[
u_a=\sum_{i=1}^3a_i\varphi_i+\sum_Hr_H\,w^H_{p,a}\Big(\frac{\cdot-z_H}{r_H}\Big),
\]
in coordinates in which the last axis is normal to the wall at $z_H$ and points into the cell of the first component of $s_H$. For $r$ small, $u_a\in W^{1,p}_0(\Om_r)$. The functions $w^H_j$ are finitely many and have support in a fixed ball. In this ball $\nabla\varphi_i(z_H+r_Hy)$ converges uniformly, on its side of the wall, to the normal vector whose length is the slope of $\varphi_i$ at $z_H$, and the convergence is uniform for $p\in J$ by Lemma~\ref{l:box}. Therefore, for fixed $\theta'$ and $r\to0$,
\[
\int\abs{\nabla u_a}^p=\lam P_p(a)+r^n\sum_H\kappa_H^nI_p\big(w^H_{p,a};s_H(a)\big)+o(r^n),\qquad\int\abs{u_a}^p=P_p(a)+O(r^{n+1}),
\]
uniformly in $p\in J$ and $a\in\Cc'$. With \eqref{e:convex}, and since $P_p$ is bounded below in $J\times\Cc'$, we obtain the bound with $C\theta'+o(1)$ in place of $\theta$, and we choose $\theta'$ small. The map $a\mapsto u_a$ is continuous and odd, and $u_a\ne0$. The last statement is \eqref{e:upper}.
\end{proof}

The following lemma gives the lower bound for $\lambda_3$. Let $a_i(u)=\int_{Q_i}u\,\varphi_i^{p-1}$, $i=1,2,3$, which are continuous linear functionals on $W^{1,p}_0(\Om_r)$ with $a_i(\varphi_j)=\delta_{ij}$.

\begin{lem}[Lower bound]\label{l:inf}
Let $M\in\R^3\setminus\{0\}$ and, for $p\in J$,
\[
\begin{gathered}
Y_r=\big\{u\in W^{1,p}_0(\Om_r):\ (a_1(u),a_2(u),a_3(u))\in\R M\big\},\\
\Lambda_r(p)=\inf\{R_p(u):u\in Y_r\setminus\{0\}\}.
\end{gathered}
\]
For every $\theta>0$ there is $r_\theta>0$ such that
\[
\lambda_3(p;\Om_r)\ge\Lambda_r(p)\ge\lam(p)+r^n\Big(\frac{F_p(M)}{P_p(M)}-\theta\Big)\qquad\text{for }p\in J,\ 0<r<r_\theta .
\]
\end{lem}
\begin{proof}
The set $Y_r$ is the set of common zeros of two continuous linear functionals, so the first inequality is \eqref{e:lower} with $k=3$. For the second one it is enough to show that, for every pair of sequences $p_k\to p$ in $J$ and $r_k\to0$, there is a subsequence with
\begin{equation}\label{e:goal}
\liminf_{k\to\infty}\ r_k^{-n}\big(\Lambda_{r_k}(p_k)-\lam(p_k)\big)\ge\frac{F_p(M)}{P_p(M)},
\end{equation}
because the right-hand side is continuous in $p$. We fix the sequences. The functions $\varphi_i$, the slopes and the functionals $a_i$ which appear below with the index $k$ are those of the exponent $p_k$, and we write $\Om_k=\Om_{r_k}$, $\Lambda_k=\Lambda_{r_k}(p_k)$ and $\J_k(\xi)=\abs\xi^{p_k-2}\xi$. The constants $C$ do not depend on $k$, and we pass to subsequences without mention.

\emph{Step 1: minimizers.} By the direct method there is $u_k\in Y_{r_k}$ with $\n{u_k}_{p_k}=1$ and $R_{p_k}(u_k)=\Lambda_k$. Since $\sum_iM_i\varphi_{i,k}\in Y_{r_k}$, we have $\Lambda_k\le\lam(p_k)$. As $u_k$ minimizes $R_{p_k}$ in the subspace $Y_{r_k}$, the linear functional $\psi\mapsto\int\J_k(\nabla u_k)\cdot\nabla\psi-\Lambda_k\int\J_k(u_k)\psi$ vanishes on $Y_{r_k}$. Since $Y_{r_k}$ is the common kernel of two linear combinations of $a_1,a_2,a_3$, this functional is a linear combination $\sum_i\alpha_{i,k}a_i$. That is,
\begin{equation}\label{e:EL}
-\Delta_{p_k}u_k=f_k:=\Lambda_k\,\J_k(u_k)+\sum_{i=1}^3\alpha_{i,k}\,\varphi_{i,k}^{p_k-1}\mathbf 1_{Q_i}\qquad\text{in }\Om_k .
\end{equation}
Testing \eqref{e:EL} with $\varphi_{i,k}$ we see that the numbers $\alpha_{i,k}$ are bounded, and by (C1)
\begin{equation}\label{e:bounded}
\n{u_k}_\infty+\n{f_k}_\infty\le C .
\end{equation}
The functions $u_k$, extended by zero, are bounded in $W^{1,s}$ of a fixed box for each $s<p$, by Hölder's inequality. So there is $u_0$ such that $u_k\to u_0$ weakly in $W^{1,s}$ for every $s<p$ and, by \eqref{e:bounded}, strongly in every $L^t$ with $t<\infty$. Hence $\n{u_0}_p=1$. By the weak lower semicontinuity of the norm of $L^s$,
\[
\n{\nabla u_0}_s\le\liminf_{k\to\infty}\,\abs{\Om_k}^{\frac1s-\frac1{p_k}}\,\n{\nabla u_k}_{p_k}\le C_0^{\frac1s-\frac1p}\lam(p)^{\frac1p},\qquad C_0=\sum_{i=1}^5\abs{Q_i},
\]
and letting $s\to p$ we get $\int\abs{\nabla u_0}^p\le\lam(p)$. Each $u_k$ has zero trace on the walls outside the holes, and the holes shrink to their centres. So the trace of $u_0$ vanishes on the faces of the cells outside any neighbourhood of these points, hence almost everywhere, and $u_0\in W^{1,p}_0\big(\bigcup_iQ_i\big)$. The first eigenvalue of $Q_1,Q_2,Q_3$ is $\lam$ and the one of $Q_4,Q_5$ is larger. Since $\int\abs{\nabla u_0}^p\le\lam\int\abs{u_0}^p$, there is equality in each cell. Therefore $u_0=0$ in $Q_4\cup Q_5$ and, since the first eigenvalue of a cube is simple,
\[
u_0=\sum_{i=1}^3a_i\varphi_i,\qquad P_p(a)=1 .
\]
By Lemma~\ref{l:cont}, the functionals $a_i$ of $u_k$ converge to $a_i$. So $a\in\R M$; that is, $a=\pm M/P_p(M)^{1/p}$.

\emph{Step 2: the solution with closed walls.} Let $\bar u_k\in W^{1,p_k}_0\big(\bigcup_iQ_i\big)$ be the solution of $-\Delta_{p_k}\bar u_k=f_k$ in each cell. By Lemma~\ref{l:box} and \eqref{e:bounded},
\begin{equation}\label{e:ubar}
\n{\bar u_k}_{C^{1,\beta}(\overline{Q_i})}\le C\qquad(1\le i\le5).
\end{equation}
Let $w_k=u_k-\bar u_k\in W^{1,p_k}_0(\Om_k)$, which is bounded. In each cell the field $X=\J_k(\nabla\bar u_k)$ is continuous up to the boundary, $\abs X\le C$, and $\dv X=-f_k$. The trace of $w_k$ on $\partial Q_i$ vanishes outside the holes. Testing \eqref{e:EL} with $w_k$, and subtracting the identities given by Lemma~\ref{l:GG} in the cells with $w=w_k$, we obtain
\[
\int_{\Om_k}\big(\J_k(\nabla u_k)-\J_k(\nabla\bar u_k)\big)\cdot\nabla w_k\le C\sum_H\int_H\abs{w_k}\le C\sum_H\int_{B_{2r_H}(z_H)}\abs{\nabla w_k},
\]
where the last inequality is Lemma~\ref{l:trace}, rescaled. Let
\[
\e_k=(\abs{\nabla\bar u_k}+\abs{\nabla w_k})^{p_k-2}\abs{\nabla w_k}^2 .
\]
Since $\abs{\nabla\bar u_k}\le C$, by Young's inequality $C\abs{\nabla w_k}\le\frac c2\e_k+C'$, with $c$ the constant of \eqref{e:mon}. Hence, by \eqref{e:mon},
\begin{equation}\label{e:energy}
\int_{\Om_k}\e_k\le Cr_k^n .
\end{equation}
In particular $\nabla w_k\to0$ in $L^1$; for $p_k<2$ we use H\"older's inequality and the bound of $\nabla\bar u_k$ and $\nabla w_k$ in $L^{p_k}$. So $w_k\to0$ and $\bar u_k\to u_0$ in $L^1$. By \eqref{e:ubar} and the Arzelà--Ascoli theorem, $\bar u_k\to u_0$ in $C^1(\overline{Q_i})$ for every $i$.

\emph{Step 3: cutting off near the holes.} We fix a hole $H$ and coordinates with origin at $z_H$ in which the last axis is normal to the wall, and we write
\[
y=\frac{x-z_H}{r_H},\qquad W_k(y)=\frac{w_k(x)}{r_H},\qquad G_k(y)=\nabla\bar u_k(x).
\]
Let $(\alpha,\beta)=s_H(a)$ be the slopes of $u_0$ at $z_H$ and $\ell=\ell_{\alpha,\beta}$. By Step 2, $G_k\to\nabla\ell$ uniformly in every fixed ball. Let $R_0>0$ be a fixed radius such that $B_{R_0}(z_H)$ only meets the two cells adjacent to $H$ and their common face. By \eqref{e:energy}, $\int_{\{\abs y<R_0/r_H\}}\e_k\,dy\le C$. Let $N\in\N$; for $k$ large, $2^{N+1}<R_0/r_H$. Among the $N$ annuli $A_R=\{R<\abs y<2R\}$, $R=2,4,\dots,2^N$, there is one, which depends on $k$ and $H$, with
\begin{equation}\label{e:goodR}
\int_{A_R}\e_k\,dy\le\frac CN .
\end{equation}
Let $\chi$ be a cut-off function with $\chi=1$ in $B_R$, $\chi=0$ outside $B_{2R}$ and $\abs{\nabla\chi}\le2/R$. Doing this at each hole, we define
\[
\hat u_k=u_k-\sum_H\chi\Big(\frac{\cdot-z_H}{r_H}\Big)\,w_k .
\]
Near each hole $\hat u_k=\bar u_k$, so $\hat u_k$ vanishes on the walls and on the holes, and $\hat u_k\in W^{1,p_k}_0\big(\bigcup_iQ_i\big)$. Let $\eta_1=\nabla(\chi W_k)$ and $\eta_2=\nabla((1-\chi)W_k)$, so that in the variables $y$ we have $\nabla u_k=G_k+\eta_1+\eta_2$ and $\nabla\hat u_k=G_k+\eta_2$. We write $G=G_k$, and $E$ is understood with the exponent $p_k$. Since the linear terms cancel,
\begin{equation}\label{e:cut}
\begin{aligned}
\abs{G+\eta_1+\eta_2}^{p_k}-\abs{G+\eta_2}^{p_k}&=\abs{G+\eta_1}^{p_k}-\abs G^{p_k}\\
&\quad+E(G,\eta_1+\eta_2)-E(G,\eta_1)-E(G,\eta_2).
\end{aligned}
\end{equation}
In $B_R$ we have $\eta_2=0$, and the last three terms cancel. In $A_R$ the function $W_k$ vanishes on the wall, because $R\ge2$, and we can apply Lemma~\ref{l:annulus} with the slopes $\alpha,\beta$, which are fixed, and with $\eps_k=\sup_{\abs y<2^{N+1}}\abs{G_k-\nabla\ell}\to0$. Since $R\le2^N$, with \eqref{e:goodR} we get
\begin{equation}\label{e:annulus}
\int_{A_R}\big(E(G,\eta_1)+E(G,\eta_2)\big)\,dy\le\frac CN+o(1)\qquad\text{as }k\to\infty,\text{ for fixed }N .
\end{equation}
We now integrate \eqref{e:cut} over $B_{2R}$, discard the term $E(G,\eta_1+\eta_2)\ge0$, and replace $G$ by $\nabla\ell$ in $\abs{G+\eta_1}^{p_k}-\abs G^{p_k}$. By the mean value theorem this produces an error of at most $C\eps_k\int_{B_{2R}}(1+\abs{\eta_1})^{p_k-1}=o(1)$, since the derivative of $\xi\mapsto\abs{\xi+\eta_1}^{p_k}-\abs\xi^{p_k}$ is $p_k(\J_k(\xi+\eta_1)-\J_k(\xi))$ and $\eta_1$ is bounded in $L^{p_k}(B_{2^{N+1}})$: we have $\abs{\nabla W_k}^{p_k}\le C\e_k+C\abs{G_k}^{p_k}$, and $W_k$ is controlled by $\nabla W_k$ through the Poincaré inequality in half balls. We obtain
\[
\int_{B_{2Rr_H}(z_H)}\big(\abs{\nabla u_k}^{p_k}-\abs{\nabla\hat u_k}^{p_k}\big)\,dx\ge r_H^n\Big(I_{p_k}(\chi W_k;\alpha,\beta)-\frac CN-o(1)\Big).
\]
By Lemma~\ref{l:dens}, $I_{p_k}(\chi W_k;\alpha,\beta)\ge-T_{p_k}(\alpha,\beta)$, and by Lemma~\ref{l:Tcont} this number tends to $-T_p(\alpha,\beta)$. Hence
\begin{equation}\label{e:local}
\int_{B_{2Rr_H}(z_H)}\big(\abs{\nabla u_k}^{p_k}-\abs{\nabla\hat u_k}^{p_k}\big)\,dx\ge-r_H^n\Big(T_p(s_H(a))+\frac CN+o(1)\Big).
\end{equation}

\emph{Step 4: conclusion.} Since $\hat u_k$ vanishes on the walls and the first eigenvalues of the five cells are at least $\lam(p_k)$, we have $\int\abs{\nabla\hat u_k}^{p_k}\ge\lam(p_k)\int\abs{\hat u_k}^{p_k}$. Moreover, since $u_k$ and $\hat u_k$ are bounded,
\[
\Big|\int\abs{u_k}^{p_k}-\int\abs{\hat u_k}^{p_k}\Big|\le C\sum_H\int_{B_{2Rr_H}(z_H)}\abs{w_k}\le C_Nr_k^{n+1},
\]
by the Poincaré inequality in half balls and the bounds of Step 3. Adding \eqref{e:local} over the holes, and recalling that $\n{u_k}_{p_k}=1$,
\[
\Lambda_k-\lam(p_k)=\int\abs{\nabla u_k}^{p_k}-\lam(p_k)\int\abs{u_k}^{p_k}\ge r_k^n\Big(F_p(a)-\frac CN-o(1)\Big).
\]
Since $F_p$ is even and homogeneous and $P_p(a)=1$, $F_p(a)=F_p(M)/P_p(M)$. For each $N$ we let $k\to\infty$, and then $N\to\infty$, and we obtain \eqref{e:goal}.
\end{proof}

Finally, we compute the eigenvalue of the odd eigenfunction.

\begin{lem}[The odd branch]\label{l:impar}
Let $\Om_r^-=\Om_r\cap\{x_1<0\}$ and $\mu_r(p)=\lambda_1(p;\Om_r^-)$. Then $\mu_r(p)$ is an eigenvalue of \eqref{e:eig} in $\Om_r$, with an eigenfunction which is odd with respect to $\sigma$, and
\[
\mu_r(p)=\lam(p)-\tau_p^*\,r^n+o(r^n)\qquad\text{as }r\to0,\text{ uniformly for }p\in J .
\]
\end{lem}
\begin{proof}
The first statement is Lemma~\ref{l:odd}. The set $\Om_r^-$ consists of the cells $Q_1$, $Q_4$ and $Q_3^-=(-\frac12,0)\times(0,1)\times\omega$ and of the holes $H_{13}$ and $H_{14}$; the hole $H_{12}$ lies in its boundary. The cell $Q_3^-$ is strictly contained in a translate of $Q_1$, so it is not resonant, and neither is $Q_4$. Only $Q_1$ has first eigenvalue $\lam$.

\emph{Upper bound.} We argue as in Lemma~\ref{l:sup}, with $\varphi_1$ in place of $\sum_ia_i\varphi_i$. Since $\varphi_1$ vanishes in $Q_3^-$ and in $Q_4$, the slopes at both holes are $(q,0)$. The radii are $r$ and $\rho r$, and we obtain $\mu_r(p)\le\lam-r^n(1+\rho^n)T_p(q,0)+o(r^n)$, uniformly for $p\in J$.

\emph{Lower bound.} We follow the proof of Lemma~\ref{l:inf}, with the following changes. Let $u_k>0$ be a first eigenfunction of $\Om_{r_k}^-$ for the exponent $p_k$ with $\n{u_k}_{p_k}=1$. It solves $-\Delta_{p_k}u_k=\mu_{r_k}(p_k)\,u_k^{p_k-1}$, without multipliers, and $\mu_{r_k}(p_k)\le\lam(p_k)$ because $Q_1\subset\Om_{r_k}^-$. As in Step 1, $u_k\to u_0$ with $u_0\ge0$, $\n{u_0}_p=1$, $\int\abs{\nabla u_0}^p\le\lam(p)$ and $u_0\in W^{1,p}_0(Q_1\cup Q_3^-\cup Q_4)$. Since $Q_3^-$ and $Q_4$ are not resonant, $u_0=\varphi_1$. Steps 2 and 3 hold without changes in the boxes $Q_1$, $Q_3^-$ and $Q_4$, with the holes $H_{13}$ and $H_{14}$, where the slopes of $u_0$ are $(q,0)$. Step 4 gives
\[
\mu_{r_k}(p_k)-\lam(p_k)\ge-r_k^n\Big((1+\rho^n)T_p(q,0)+\frac CN+o(1)\Big).\qedhere
\]
\end{proof}

\section{Proof of the theorems}\label{s:proofs}

\begin{thm}\label{t:precise}
Let $n\ge2$, let $J$ be a nonempty compact subset of $(1,2)$ or of $(2,\infty)$, and let $\Om_r$ be the domain of Section~\ref{s:domain}, with $\rho$ and $K$ given by Lemma~\ref{l:param}. Then, as $r\to0$ and uniformly for $p\in J$,
\[
\begin{gathered}
\lambda_2(p;\Om_r)\le\lam+c_2(p)\,r^n+o(r^n),\qquad\mu_r(p)=\lam-\tau_p^*\,r^n+o(r^n),\\
\lambda_3(p;\Om_r)\ge\lam+c_3(p)\,r^n-o(r^n),
\end{gathered}
\]
where $\mu_r(p)=\lambda_1(p;\Om_r\cap\{x_1<0\})$ is an eigenvalue of $\Om_r$ with an odd eigenfunction. In particular, there is $r_0>0$ such that
\[
\lambda_2(p;\Om_r)<\mu_r(p)<\lambda_3(p;\Om_r)\qquad\text{for every }p\in J\text{ and }0<r<r_0 .
\]
\end{thm}
\begin{proof}
The three expansions are Lemma~\ref{l:sup} with $k=2$ and $\Cc'=\Cc$, Lemma~\ref{l:impar}, and Lemma~\ref{l:inf}. The last statement follows from \eqref{e:gapJ}.
\end{proof}

\begin{proof}[Proof of Theorems~\ref{t:main} and~\ref{t:interval}]
Theorem~\ref{t:main} is the case $J=\{p\}$ of Theorem~\ref{t:interval}, so we prove the latter. It remains to replace $\Om_r$ by a smooth domain, the same one for every $p\in J$. Let $g_0$ be as in \eqref{e:gapJ} and let $b(p)=\lam(p)-\tau_p^*r^n$, which is continuous. By Lemma~\ref{l:sup}, with $\Cc'=\Cc$, and by Lemmas~\ref{l:impar} and~\ref{l:inf}, we can fix $r$ such that, for every $p\in J$,
\begin{equation}\label{e:fix}
\max_{a\in\Cc}R_p(u_a)<b(p)-\tfrac{g_0}2r^n,\qquad\abs{\mu_r(p)-b(p)}<\tfrac{g_0}8r^n,\qquad\lambda_3(p;\Om_r)>b(p)+\tfrac{g_0}2r^n .
\end{equation}

We construct domains $\Om^1\subset\Om^2\subset\cdots$ of class $C^\infty$, invariant under $\sigma$, whose union is $\Om_r$. Let $\psi_0\in C^\infty(\Om_r)$ be positive with $\psi_0(x)\to\infty$ as $x\to\partial\Om_r$, and let $\psi=\psi_0+\psi_0\circ\sigma$. Since $\Om_r$ is connected and meets $\{x_1=0\}$, there are connected compact sets $K_1\subset K_2\subset\cdots$ with $\sigma(K_j)=K_j$ whose interiors cover $\Om_r$: one takes a connected compact set which contains a point of $\{x_1=0\}$, and adds to it its reflection. By Sard's theorem there are regular values $t_1<t_2<\cdots$ of $\psi$ with $K_j\subset\{\psi<t_j\}$. Let $\Om^j$ be the connected component of $\{\psi<t_j\}$ which contains $K_j$. Its boundary is of class $C^\infty$ because $t_j$ is a regular value, and it is invariant because $\sigma$ permutes the components and fixes $K_j$.

We claim that there is $j$ such that, for every $p\in J$,
\begin{equation}\label{e:smooth}
\lambda_2(p;\Om^j)<b(p)-\tfrac{g_0}4r^n,\qquad\lambda_1(p;\Om^j\cap\{x_1<0\})<b(p)+\tfrac{g_0}4r^n .
\end{equation}
Let $\bar p\in J$. By compactness and density, the map $a\mapsto u_a$ given by Lemma~\ref{l:sup} for $\bar p$ can be approximated, uniformly on $\Cc$, by a continuous odd map $a\mapsto v_a$ with values in a finite-dimensional subspace of $C^\infty_c(\Om_r)$. By \eqref{e:fix} we may assume that $v_a\ne0$ and $\max_{a\in\Cc}R_{\bar p}(v_a)<b(\bar p)-\frac{g_0}2r^n$. The functions $v_a$ and their gradients are uniformly bounded, so $R_p(v_a)$ is continuous in $(p,a)$ and we have $\max_{a\in\Cc}R_p(v_a)<b(p)-\frac{g_0}4r^n$ for $p$ in a neighbourhood of $\bar p$. The supports of all the functions $v_a$ are contained in a compact subset of $\Om_r$, hence in $\Om^j$ for $j$ large, and \eqref{e:upper} gives the first inequality of \eqref{e:smooth} in the neighbourhood. In the same way, with one function of $C^\infty_c(\Om_r\cap\{x_1<0\})$, we obtain the second one. We cover $J$ with finitely many of these neighbourhoods and take the largest $j$. This proves the claim.

Let $\Om=\Om^j$ and $\mu(p)=\lambda_1(p;\Om\cap\{x_1<0\})$. Since $\Om\subset\Om_r$, we have $\mu(p)\ge\mu_r(p)$ and $\lambda_3(p;\Om)\ge\lambda_3(p;\Om_r)$. By \eqref{e:fix} and \eqref{e:smooth}, for every $p\in J$,
\[
\lambda_2(p;\Om)<b(p)-\tfrac{g_0}4r^n<\mu(p)<b(p)+\tfrac{g_0}4r^n<\lambda_3(p;\Om).
\]
The number $\mu(p)$ is an eigenvalue of the $p$-Laplacian in $\Om$ by Lemma~\ref{l:odd}. Since $\Om$ is connected, its eigenfunction has two nodal domains. Since the sequence $(\lambda_k(p;\Om))_k$ is nondecreasing, $\mu(p)$ is not an LS eigenvalue.
\end{proof}

\begin{rem}[Other minimax sequences]\label{r:other}
The genus can be replaced by other topological indices. Let $(\nu_k)_k$ be a nondecreasing sequence of eigenvalues such that $\nu_k\ge\lambda_k$ and such that $\nu_2\le\max_{S^1}R\circ g$ for every continuous odd map $g$ from the circle $S^1$ into $W^{1,p}_0(\Om)\setminus\{0\}$. This is the case of the sequence of Drábek and Robinson \cite{DR}, defined with odd continuous images of spheres, and of the sequence defined with the cohomological index \cite{PAO}, which lies between the other two; see \cite[Remark~5.12]{FBS}. In the proof above the upper bound for $\lambda_2$ is obtained with the maps $a\mapsto u_a$ and $a\mapsto v_a$ on $\Cc$, which are odd continuous images of a circle. Hence $\nu_2<\mu<\lambda_3\le\nu_3$, both in $\Om_r$ and in $\Om$, and $\mu$ does not belong to such a sequence either.
\end{rem}

\begin{rem}[The case $p=2$]
For $p=2$ the function $T$ is a quadratic form, $F/P$ is the Rayleigh quotient of a symmetric $3\times3$ matrix, and each of its critical values is one of its three minimax levels. Accordingly $\Theta(2)=4$, the two numbers in \eqref{e:levels} are equal, and no choice of $\rho$ is possible.
\end{rem}

\section{Rooms and passages}\label{s:tubes}

In the domain $\Om_r$ the cells share their walls. In this section we show that the holes can be replaced by short tubes. The result is a Lipschitz domain made of disjoint boxes which are connected by cylinders, as in the classical examples. The proof is the same up to three changes, which we describe.

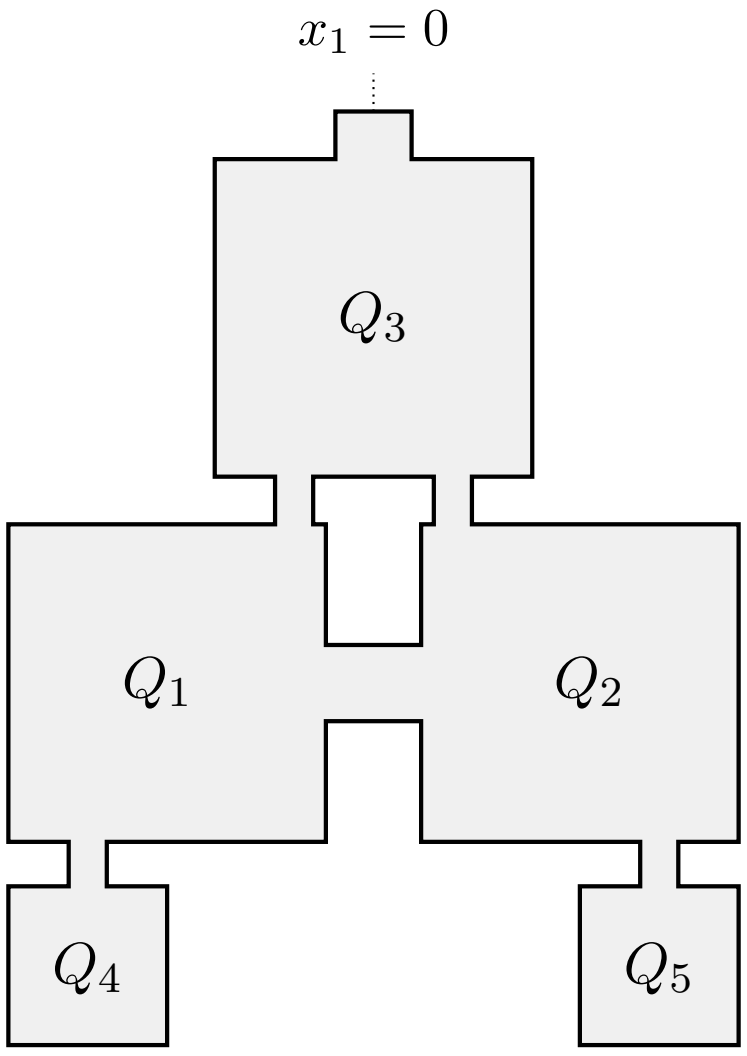
\begin{figure}[ht]
\centering
\begin{tikzpicture}[scale=2.1]
\draw[thick,fill=gray!12] (-0.31,0)--(-1.15,0)--(-1.15,-1)--(-0.96,-1)--(-0.96,-1.14)--(-1.15,-1.14)--(-1.15,-1.64)--(-0.65,-1.64)--(-0.65,-1.14)--(-0.84,-1.14)--(-0.84,-1)--(-0.15,-1)--(-0.15,-0.62)--(0.15,-0.62)--(0.15,-1)--(0.84,-1)--(0.84,-1.14)--(0.65,-1.14)--(0.65,-1.64)--(1.15,-1.64)--(1.15,-1.14)--(0.96,-1.14)--(0.96,-1)--(1.15,-1)--(1.15,0)--(0.31,0)--(0.31,0.15)--(0.5,0.15)--(0.5,1.15)--(0.12,1.15)--(0.12,1.3)--(-0.12,1.3)--(-0.12,1.15)--(-0.5,1.15)--(-0.5,0.15)--(-0.31,0.15)--cycle;
\draw[thick,fill=white] (-0.19,0)--(-0.15,0)--(-0.15,-0.38)--(0.15,-0.38)--(0.15,0)--(0.19,0)--(0.19,0.15)--(-0.19,0.15)--cycle;
\node at (-0.68,-0.5) {$Q_1$};
\node at (0.68,-0.5) {$Q_2$};
\node at (0,0.65) {$Q_3$};
\node at (-0.9,-1.4) {$Q_4$};
\node at (0.9,-1.4) {$Q_5$};
\draw[densely dotted] (0,1.3)--(0,1.42) node[above] {\small$x_1=0$};
\end{tikzpicture}
\caption{The domain $\Om_r^L$ in the plane. The upper cylinder is a blind passage, with the same radius as the passage between $Q_1$ and $Q_2$ and half of its length.}\label{f:tubes}
\end{figure}

Let $L>0$. For $R>0$, a \emph{passage of radius $R$} is a cylinder of radius $R$ and length $2LR$, and a \emph{blind passage of radius $R$} is a cylinder of radius $R$ and length $LR$, which is open only at one end. We pull the cells of Section~\ref{s:domain} apart. We translate $Q_1$ and $Q_2$ by $\mp LKr\,e_1$ and $Q_3$ by $2Lr\,e_2$, and we connect $Q_1$ and $Q_2$ with a passage of radius $Kr$ whose axis is orthogonal to the faces at their centres, and $Q_3$ with $Q_1$ and with $Q_2$ with passages of radius $r$ and axes $x_1=\mp\frac14$. We translate $Q_4$ and $Q_5$ by $\mp LKr\,e_1-2L\rho r\,e_2$, and we connect them with $Q_1$ and $Q_2$ with passages of radius $\rho r$ and axes $x_1=\mp(\frac34+LKr)$. All the passages are centred in the variables of $\omega$. Finally, we add a blind passage of radius $Kr$ at the centre of the upper face of $Q_3$. We call $\Om_r^L$ the resulting domain, which includes the open mouths of the passages. It is a bounded Lipschitz domain, invariant under $\sigma$; see Figure~\ref{f:tubes}. The role of the blind passage is explained below.

\begin{thm}\label{t:tubes}
Let $n\ge2$, let $J$ be a nonempty compact subset of $(1,2)$ or of $(2,\infty)$, and let $L>0$. There are $\rho,K,r_0>0$ such that, for every $p\in J$ and $0<r<r_0$, the $p$-Laplacian in $\Om_r^L$ has an eigenvalue strictly between $\lambda_2(p;\Om_r^L)$ and $\lambda_3(p;\Om_r^L)$, with an eigenfunction which is odd with respect to $\sigma$.
\end{thm}

\subsection{The problem at a passage}
Let
\[
S_L=\{\abs{y_n}\le L,\ \abs{y'}\ge1\},\qquad D_L=\R^n\setminus S_L,\qquad\ell^L_{\alpha,\beta}(y)=\alpha(y_n-L)^++\beta(y_n+L)^- .
\]
Let $\W_L$ be the set of Lipschitz functions with compact support which vanish on $S_L$, and let $I^L(w;\alpha,\beta)$ and $T^L(\alpha,\beta)$ be defined as in Section~\ref{s:hole}, with $\ell^L_{\alpha,\beta}$ and $\W_L$. The last term of \eqref{e:I} becomes a sum of two integrals, one on each mouth $\{y_n=\pm L,\ \abs{y'}<1\}$. With this change Lemma~\ref{l:T}(a), (c), Lemma~\ref{l:dens}, Lemma~\ref{l:Tcont} and Proposition~\ref{p:clark} hold for $T^L$, with the same proofs. Lemma~\ref{l:dens} is now simpler, because $D_L$ is a Lipschitz domain. For the cut-off functions we use half balls and half annuli centred at the centres of the two mouths, and $\chi=1$ in the passage. In Proposition~\ref{p:clark} the gradients of $\ell^L_{\alpha,0}$ and $\ell^L_{0,\beta}$ have again disjoint supports, $D_L$ is connected, and we use Hopf's lemma at a point of the face $\{y_n=L,\ \abs{y'}>1\}$.

\begin{figure}[ht]
\centering
\begin{tikzpicture}[scale=0.8]
\begin{scope}
\fill[gray!10] (-2.8,0.5) rectangle (2.8,1.9) (-2.8,-1.9) rectangle (2.8,-0.5) (-0.6,-0.51) rectangle (0.6,0.51);
\draw[very thick] (-2.8,0.5)--(-0.6,0.5)--(-0.6,-0.5)--(-2.8,-0.5) (2.8,0.5)--(0.6,0.5)--(0.6,-0.5)--(2.8,-0.5);
\node at (-1.7,0) {\small$S_L$};\node at (1.7,0) {\small$S_L$};
\node at (0,1.25) {\small$\alpha(y_n-L)^+$};\node at (0,-1.25) {\small$\beta(y_n+L)^-$};
\draw[<->] (3.1,-0.5)--(3.1,0.5) node[midway,right] {\small$2L$};
\node at (0,-2.35) {\small (a)};
\end{scope}
\begin{scope}[xshift=8cm]
\fill[gray!10] (-2.8,0.5) rectangle (2.8,1.9) (-0.6,0) rectangle (0.6,0.51);
\draw[very thick] (-2.8,0.5)--(-0.6,0.5)--(-0.6,0)--(0.6,0)--(0.6,0.5)--(2.8,0.5);
\node at (0,1.25) {\small$\alpha(y_n-L)^+$};
\draw[<->] (3.1,0)--(3.1,0.5) node[midway,right] {\small$L$};
\node at (0,-2.35) {\small (b)};
\end{scope}
\end{tikzpicture}
\caption{(a) The problem at a passage, which defines $T^L(\alpha,\beta)$. (b) The problem at a blind passage, which defines $\vartheta$. If $\beta=-\alpha$, the odd solution of (a) consists of two copies of (b) with opposite signs.}\label{f:pass}
\end{figure}
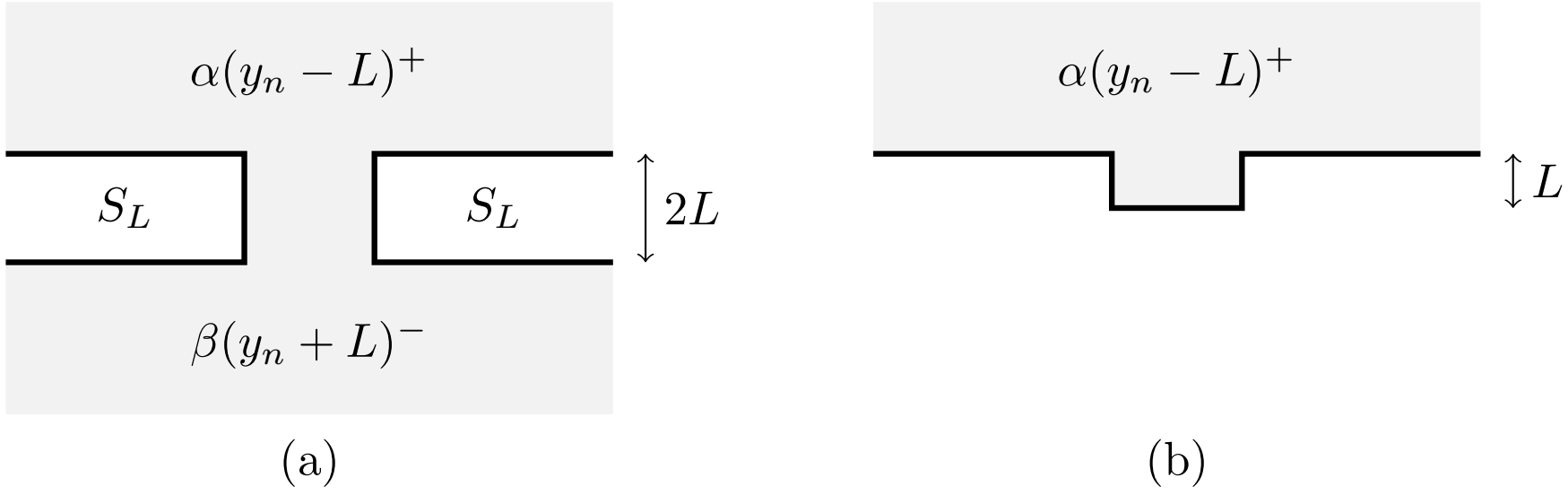

The difference is that $T^L(\alpha,-\alpha)$ is not zero. Let $\W_L^+$ be the set of the functions of $\W_L$ which vanish in $\{y_n\le0\}$, and
\[
\vartheta=\vartheta_p=-\inf_{w\in\W_L^+}I^L(w;1,0) .
\]
This is the energy released by a blind passage, see Figure~\ref{f:pass}, and by homogeneity the infimum of $I^L(\cdot\,;\alpha,0)$ in $\W_L^+$ is $-\vartheta\abs\alpha^p$. The set $D_L\cap\{y_n>0\}$ is also a Lipschitz domain, so Lemma~\ref{l:dens} holds for $\W_L^+$. As for $T^L$, we have $0<\vartheta<\infty$, the function $\vartheta_p$ is continuous in $p$, and the minimizing sequences for $\alpha=1$ converge, together with their gradients and in $L^p_{loc}$, to a function whose sum with $\ell^L_{1,0}$ we call $V$. The function $V$ is positive and $p$-harmonic in $D_L\cap\{y_n>0\}$, with zero trace on the boundary.

\begin{lem}[Blind passages]\label{l:blind}
For $\alpha,\beta\in\R$ let $\hat T(\alpha,\beta)=T^L(\alpha,\beta)-\vartheta\big(\abs\alpha^p+\abs\beta^p\big)$. Then $\hat T(\alpha,-\alpha)=0$, and $\hat T(\alpha,\beta)>0$ if $\beta\ne-\alpha$. Moreover, the infimum which defines $T^L(\alpha,-\alpha)$ does not change if we only consider functions which are odd in $y_n$.
\end{lem}
\begin{proof}
For a function $w$ let $w^*(y',y_n)=w(y',-y_n)$. If $w_1,w_2\in\W_L^+$, the supports of $w_1$ and $w_2^*$ are separated by $\{y_n=0\}$, so
\begin{equation}\label{e:split}
I^L(w_1+w_2^*;\alpha,\beta)=I^L(w_1;\alpha,0)+I^L(w_2;\beta,0),
\end{equation}
and taking infima we get $\hat T\ge0$.

Let $\beta=-\alpha$. Since $\ell^L_{\alpha,-\alpha}$ is odd in $y_n$, $I^L(-w^*;\alpha,-\alpha)=I^L(w;\alpha,-\alpha)$. By convexity, the odd part $\frac12(w-w^*)$ has at most the same energy as $w$, which is the last statement. An odd function $w\in\W_L$ vanishes on $\{y_n=0\}$, so it is of the form $w_1-w_1^*$ with $w_1\in\W_L^+$. By \eqref{e:split} its energy is at least $-2\vartheta\abs\alpha^p$. Hence $\hat T(\alpha,-\alpha)=0$.

Let $\beta\ne-\alpha$, and let $w_1^k,w_2^k\in\W_L^+$ be minimizing sequences for the slopes $\alpha$ and $\beta$. By \eqref{e:split}, the energies of $v_k=w_1^k+(w_2^k)^*$ converge to $-\vartheta(\abs\alpha^p+\abs\beta^p)$. In the passage $\ell^L_{\alpha,\beta}=0$, and $\nabla v_k$ converges in $L^p_{loc}$ to $\nabla u$, where $u=\alpha V$ if $y_n>0$ and $u=\beta V^*$ if $y_n<0$. On $\{y_n=0\}$, $\abs{y'}<1$, the function $V$ is of class $C^1$ up to the boundary, by odd reflection, and $\partial_nV>0$ by Hopf's lemma. Let $\zeta\ge0$ be a nontrivial smooth function supported in a small cube centred at the origin, with $\zeta(0)>0$. By Lemma~\ref{l:GG} in the two halves of the cube,
\[
\int\J(\nabla u)\cdot\nabla\zeta=-\big(\J(\alpha)+\J(\beta)\big)\int_{\{y_n=0\}}(\partial_nV)^{p-1}\zeta\,dy'\ne0 .
\]
By \eqref{e:E}, $\lim_k\big(I^L(v_k+s\zeta;\alpha,\beta)-I^L(v_k;\alpha,\beta)\big)$ is equal to $ps\int\J(\nabla u)\cdot\nabla\zeta+O(\abs s^{\min\{2,p\}})$, which is negative for a suitable small $s$. Therefore $-T^L(\alpha,\beta)<-\vartheta(\abs\alpha^p+\abs\beta^p)$.
\end{proof}

\subsection{The reduced function}
Let $\tau_p=T_p^L(q,0)$. Since a blind passage with slope $\alpha$ releases the energy $\vartheta\abs\alpha^p$, and since the slope of $\varphi_3$ at the centre of the upper face of $Q_3$ is also $q'$, the function $F_p$ is now
\[
\begin{aligned}
F_p(a)=&-K^n\,T_p^L(q'a_1,q'a_2)-K^n\vartheta_p\,\abs{q'a_3}^p\\
&-T_p^L(qa_1,qa_3)-T_p^L(qa_2,qa_3)-\rho^n\tau_p\big(\abs{a_1}^p+\abs{a_2}^p\big).
\end{aligned}
\]
By the definition of $\hat T$,
\begin{equation}\label{e:FL}
\begin{aligned}
F_p(a)+K^n\vartheta_p(q')^pP_p(a)=&-K^n\,\hat T_p(q'a_1,q'a_2)-T_p^L(qa_1,qa_3)\\
&-T_p^L(qa_2,qa_3)-\rho^n\tau_p\big(\abs{a_1}^p+\abs{a_2}^p\big).
\end{aligned}
\end{equation}
This is the reason for the blind passage. The odd eigenfunction sees the two halves of the passage between $Q_1$ and $Q_2$ as blind passages, and this lowers the levels of $Q_1$ and $Q_2$ by an amount which grows with $K$. The blind passage at $Q_3$ lowers the third level by exactly the same amount, \emph{for every} $p$. The multiple of $P_p$ in \eqref{e:FL} only shifts all the levels. The right-hand side has the form of the function $F_p$ of Section~\ref{s:domain}, and $\hat T_p$ has the two properties of $T_p$ that we used in the term with $K$.

\begin{lem}\label{l:paramL}
Lemma~\ref{l:param} holds for this function $F_p$, with $\tau_p^*=(1+\rho^n)\tau_p+K^n\vartheta_p(q')^p$.
\end{lem}
\begin{proof}
By \eqref{e:FL}, $F_p(1,-1,0)=-\tau_p^*P_p(1,-1,0)$. In place of \eqref{e:levels} we have
\[
F_p(0,0,1)+\tau_p^*=(\rho^n-1)\,\tau_p,\qquad F_p(1,-1,1)+3\tau_p^*=\big(\rho^n-1+4-\Theta^L(p)\big)\,\tau_p,
\]
where $\Theta^L(p)=\big(T_p^L(1,1)+T_p^L(1,-1)\big)/T_p^L(1,0)$. By Proposition~\ref{p:clark} for $T^L$, $\Theta^L(p)>4$ if $p<2$ and $\Theta^L(p)<4$ if $p>2$. The numbers on the left do not depend on $K$, and for $a_1+a_2\ne0$ the function $F_p(a)+\tau_p^*P_p(a)$ tends to $-\infty$ as $K\to\infty$, because $\hat T_p(q'a_1,q'a_2)>0$. The rest of the proof is the same.
\end{proof}

\begin{proof}[Proof of Theorem~\ref{t:tubes}]
The numbers $c_2(p)<-\tau_p^*<c_3(p)$ are defined as in \eqref{e:C}. We show that Theorem~\ref{t:precise} holds for $\Om_r^L$, and we only indicate the changes in the proofs of Section~\ref{s:asym}. Now $Q_i$, $\varphi_i$ and $a_i(u)$ refer to the translated cells, and the constants may also depend on $L$. For a passage, $z_H$ is its centre, so in the variable $y=(x-z_H)/r_H$ it is the set $\{\abs{y_n}<L,\ \abs{y'}<1\}$. For the blind passage, $z_H$ is the centre of its closed end, $y_n$ points into $Q_3$, $\kappa_H=K$, the slope is $q'a_3$, and $T_p(s_H(a))$ is replaced by $\vartheta_p\abs{q'a_3}^p$. Since the translations tend to zero with $r$, the slopes at the mouths converge to $q$ and $q'$, uniformly for $p\in J$.

\emph{Upper bound.} In Lemma~\ref{l:sup} the functions $w$ belong to $\W_L$, and to $\W_L^+$ at the blind passage. The sum $\sum_ia_i\varphi_i$ and the functions $\ell^L_{\alpha,\beta}$ vanish in the gaps and in the passages, and the proof is the same.

\emph{Lower bound.} \emph{Step 1.} The passages have measure $O(r^n)$. The functions $u_k$ vanish on the faces of the translated cells outside the mouths. We apply the arguments in each cell to the functions translated back to the fixed cell. The translations tend to zero, so the limits are the same, the trace of $u_0$ vanishes on the faces of the cells, and the rest does not change. \emph{Step 2.} The function $\bar u_k$ is the solution in the cells, extended by zero. In the passages $w_k=u_k$, and the estimate of the energy has the additional term $\int f_ku_k$ on the passages, which is $O(r_k^n)$ by \eqref{e:bounded}. So \eqref{e:energy} holds. \emph{Step 3.} At each mouth we use half annuli centred at the centre of the mouth, contained in the adjacent cell, with the same $R$ for the two mouths of a passage, and $\chi=1$ in the passages. Lemma~\ref{l:annulus} is proved in each half annulus separately, so it applies. In the passages $G=0$ and $\e_k=\abs{\nabla w_k}^{p_k}$, and $w_k$ is controlled by its gradient because it vanishes on the lateral boundary. We obtain \eqref{e:local} with $T_p^L(\alpha,\beta)$, and with $\vartheta_p\abs\alpha^p$ at the blind passage. \emph{Step 4} is the same.

\emph{Odd branch.} Let $\mu_r(p)=\lambda_1\big(p;\Om_r^L\cap\{x_1<0\}\big)$, which is an eigenvalue by Lemma~\ref{l:odd}. It is the minimum of $R_p$ among the odd functions of $W^{1,p}_0(\Om_r^L)\setminus\{0\}$, because each of them is a limit of odd functions of $C^\infty_c(\Om_r^L)$, which vanish on $\{x_1=0\}$. For the upper bound we use the functions $u_a$ of Lemma~\ref{l:sup} with $a=(1,-1,0)$. By the last statement of Lemma~\ref{l:blind} we can take $w^H$ odd in $y_n$ at the passage between $Q_1$ and $Q_2$. On the right half we take the functions $-w^H\circ\sigma$ of the left half, and we take $w^H=0$ at the blind passage. Then $u_a$ is odd. Hence $\mu_r(p)\le\lam-\tau_p^*r^n+o(r^n)$. For the lower bound, let $u_k$ be odd minimizers with $\n{u_k}_{p_k}=1$. They are eigenfunctions, so we have \eqref{e:EL} without multipliers, and $\mu_{r_k}(p_k)\le\lam(p_k)$ because $\varphi_1-\varphi_2$ is odd. The limit $u_0$ of Step 1 is odd, hence $u_0=\pm2^{-1/p}(\varphi_1-\varphi_2)$. The other steps do not change, and they give $\mu_{r_k}(p_k)\ge\lam(p_k)+r_k^n\big(\frac12F_p(1,-1,0)-o(1)\big)=\lam(p_k)-\tau_p^*r_k^n-o(r_k^n)$.
\end{proof}

The same exhaustion argument of Section~\ref{s:proofs} gives smooth domains. In our proof the length of the passages is proportional to their radius. We do not know what happens with passages of fixed length. The coupling between two cells should then be exponentially small in $1/r$, and our errors are $o(r^n)$ with no rate.

\section{Final remarks}\label{s:concl}

We have shown that the LS procedure does not give the whole spectrum for any $p\ne2$ and in any
dimension $n\ge2$, and that a non-LS eigenvalue can already appear in the first gap where this is
possible. It has a quite simple eigenfunction, with two nodal domains, which is the odd reflection of a first
eigenfunction.

Let us say clearly what the result does not cover. One domain works for all the exponents of a compact subset of $(1,2)$ or of $(2,\infty)$, but
we do not know whether there is one domain which has non-LS eigenvalues for every $p\ne2$. In our
construction the parameter $\rho$ has to be larger than $1$ for $p<2$ and smaller than $1$ for $p>2$. The argument is
not quantitative, since the size of the holes comes from compactness arguments. Moreover, our domains are
far from convex. For $p$ close to $2$ there are convex examples, the boxes of \cite{FBS} and, for each such $p$, the convex domains which are close to them, and it
would be interesting to know whether a rectangle has non-LS eigenvalues when $p$ is far from $2$.
Clearly, the main open problem in this subject is still whether $\sigma_p(\Om)$ is discrete for a
fixed $p\ne2$, and we say nothing about it. For $p$ close to $2$ there are partial answers, for the lower part of the spectrum, in \cite{FBS}.

Another question is the description of the whole spectrum of $\Om_r$ near $\lam$. We expect that, for
$r$ small, these eigenvalues are $\lam+r^n(\kappa+o(1))$, where $\kappa$ is a critical value of $F/P$,
in analogy with what happens near a multiple eigenvalue of the Laplacian \cite{FBS}. This would
require to know more about $T$, starting with its differentiability. It would also be interesting to know the function $\Theta(p)$ of \eqref{e:theta}, and in particular whether it is decreasing, as the computations suggest. Let us remark that $F/P$ is a
nonlinear analogue of the Rayleigh quotient of a weighted graph with three vertices, and that
$p$-Laplacians on graphs are known to have eigenvalues which are not variational \cite{Zha}. In fact, Colbrook \cite{Col} has recently shown that, for every
$p\ne2$, the $p$-Laplacian of a complete graph with $m$ vertices and suitable weights has at least $(3^m-2^{m+1}+3)/2$ eigenvalues, and that the number of eigenvalues is always finite. With
more boxes one obtains other graphs, and it is natural to ask which configurations of non-LS
eigenvalues, and in which gaps of the LS sequence, can be produced in this way.

\section*{Acknowledgements}

% TODO (autores): confirmar los subsidios de este trabajo.
This work was partially supported by the Consejo Nacional de Investigaciones Cient\'ificas y
T\'ecnicas (CONICET) [grant numbers PIP 11220150100032CO and PIP 11220200102851CO].

\section*{AI use declaration}

% TODO (autores): revisar junto con la del otro articulo.
The AI models Opus (version 5.6) and Fable (version 5.2), of the Claude family (Anthropic), were used
in December 2026 as follows. The first construction, the proofs and the first version of this manuscript
were produced with them, at the request and under the direction of the authors. The present
construction, with three equal cubes and one domain for each compact set of exponents, was proposed by the authors, and its proof
was written with AI assistance. AI was also used to
look for errors in the proofs, to search the literature, and for the numerical values of Remark~\ref{r:theta}. The authors are accountable for the whole content of the paper. No AI
tool is an author of this work.

\end{document}